\documentclass[11pt]{article}
\usepackage[T1]{fontenc}
\usepackage{lmodern}
\usepackage{amsmath,amssymb,amsthm}
\usepackage{tikz}
\usepackage[letterpaper,textwidth=6.3in,top=0.8in,bottom=0.85in]{geometry}
\usepackage[hidelinks]{hyperref}
\colorlet{proofblue}{blue!58!black}
\colorlet{prooforange}{orange!67!black}
\tikzset{
  proof vertex/.style={circle,fill=black!85,inner sep=0pt,minimum size=4pt},
  proof edge/.style={draw=black!60,line width=0.55pt},
  proof highlight/.style={draw=proofblue,line width=0.9pt},
  proof missing/.style={draw=prooforange,densely dashed,line width=0.85pt}
}
\hypersetup{
  pdftitle={Crossing Numbers of Complete Graphs with a Matching or a Hamiltonian Cycle Removed},
  pdfauthor={Ankan Sadhu},
  pdfkeywords={crossing number, complete multipartite graph, matching,
    Hamiltonian cycle, polynomial interpolation}
}

\newcommand{\figureaidisclosure}{\space [Figure made with GPT-6 assistance]}

\DeclareMathOperator{\crn}{cr}
\newtheorem{theorem}{Theorem}
\newtheorem{lemma}{Lemma}
\title{\bfseries Crossing Numbers of Complete Graphs\\
  with a Matching or a Hamiltonian Cycle Removed}
\author{Ankan Sadhu\\[0.45em]
  \normalsize Department of Computer Science and Engineering\\
  \normalsize Government College of Engineering and Ceramic Technology\\
  \normalsize Kolkata, India\\
  \normalsize Corresponding author:
  \href{mailto:ankan-sadhu-br24-3003@gcect.ac.in}{\texttt{ankan-sadhu-br24-3003@gcect.ac.in}}}
\date{}

\begin{document}
\maketitle

\begin{abstract}
We determine the crossing number of a complete graph with a matching
(a set of vertex-disjoint edges) of \(t\) edges removed.
On \(2k\) and \(2k+1\) vertices the values are
\(\bigl(\binom{k}{2}-t\bigr)\binom{k-1}{2}\) and
\(\binom{k}{2}^{2}-t\binom{k}{2}+\binom{t}{2}\), respectively.
This resolves the conjectures of Mohar (2020) and Felsner (2026)
and proves Harborth's 1971 conjecture for complete multipartite graphs
with parts of size at most two. We also prove Guy and Hill's 1973
conjecture that deleting a Hamiltonian cycle (a cycle through every
vertex) from a complete graph on \(n\ge3\) vertices yields a graph with
crossing number \((n-3)^2(n-5)^2/64\) for odd \(n\) and
\(n(n-4)(n-6)^2/64\) for even \(n\). The odd-order lower bounds use a
signed intersection identity and polynomial interpolation. At even
order, the proof for Hamiltonian cycle deletion reduces to odd order,
and the matching proof uses deletion and induction.
\end{abstract}

\noindent\textbf{Keywords}\par
{\small\noindent crossing number; complete multipartite graph; matching;
Hamiltonian cycle; polynomial interpolation\par}

\section{Introduction}
Determining the crossing numbers of nearly complete graphs
has led to several longstanding conjectures. In this paper,
we determine the crossing numbers of complete graphs with
a matching or a Hamiltonian cycle removed. A \emph{Hamiltonian
cycle} is a cycle that visits every vertex of a graph exactly once.
We resolve the conjectures of Mohar and Felsner on matching
deletion and the conjecture of Guy and Hill on Hamiltonian cycle
deletion.

\begin{figure}[!htbp]
 \centering
 \begin{tikzpicture}[every node/.style={font=\small}]
   \foreach \shift/\kind in {0/0,5.7/1} {
     \begin{scope}[xshift=\shift cm]
       \foreach \idx in {0,...,5} {
         \pgfmathsetmacro{\angle}{90-60*\idx}
         \coordinate (v\idx) at (\angle:1.02);
       }
       \foreach \idx in {0,...,4} {
         \pgfmathtruncatemacro{\next}{\idx+1}
         \foreach \jdx in {\next,...,5} {
           \pgfmathtruncatemacro{\deleted}{
             (\kind==0) ? (mod(\idx,2)==0 && \jdx==\idx+1)
               : (\jdx==\idx+1 || (\idx==0 && \jdx==5))}
           \ifnum\deleted=1\relax
             \draw[proof missing] (v\idx)--(v\jdx);
           \else
             \draw[proof edge,draw=black!42] (v\idx)--(v\jdx);
           \fi
         }
       }
       \foreach \idx in {0,...,5} {
         \pgfmathsetmacro{\angle}{90-60*\idx}
         \pgfmathtruncatemacro{\numberlabel}{\idx+1}
         \node[proof vertex] at (v\idx) {};
         \node at (\angle:1.24) {\(\numberlabel\)};
       }
       \ifnum\kind=0\relax
         \node at (0,-1.47) {Delete a perfect matching};
       \else
         \node at (0,-1.47) {Delete a Hamiltonian cycle};
       \fi
     \end{scope}
   }
 \end{tikzpicture}
 \caption{Schematics of two deletions from \(K_6\). The dashed edges
 give the matching \(12,34,56\) on the left and the Hamiltonian
 cycle \(1,2,3,4,5,6,1\) on the right. The solid edges give
 the two resulting graphs.\figureaidisclosure}
 \label{fig:deleted-families}
\end{figure}
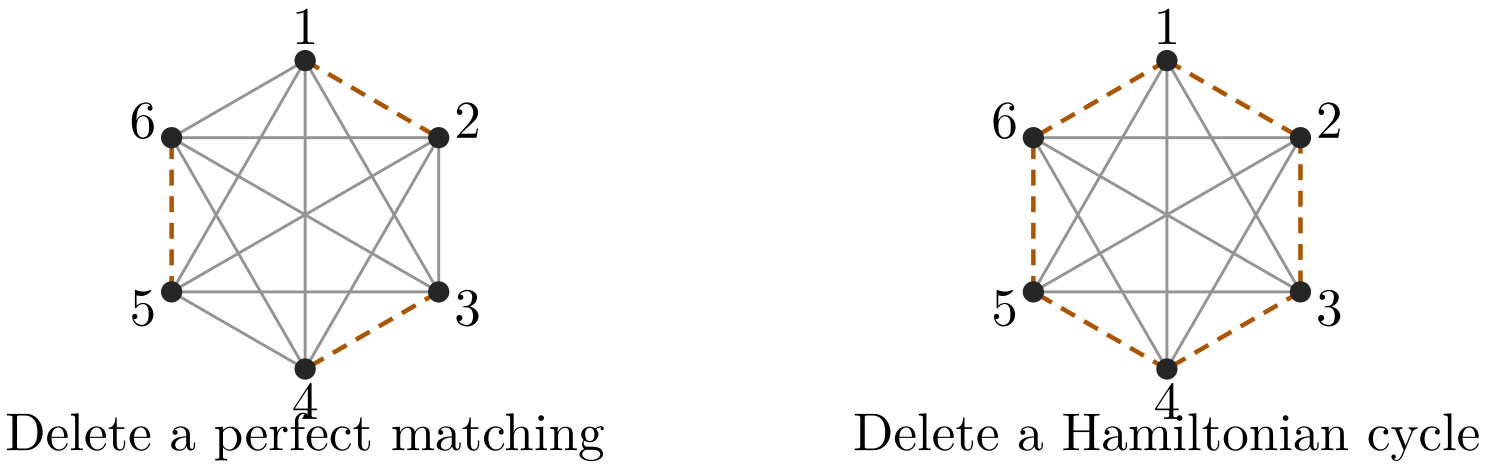

Start with a drawing of a complete graph and erase a specified
set of edges. The remaining crossings give an upper bound for
the graph after deletion. A lower bound must hold for every drawing
of that graph. We determine the crossing number for the two types
of deletion illustrated in Figure~\ref{fig:deleted-families}.

All graphs are finite and simple. In a drawing of a graph \(G\) in
the plane, the vertices are distinct points, and each edge is a simple
arc joining its endpoints and avoiding all other vertices. The edge
interiors meet only at finitely many proper crossings. At each
crossing exactly two edges meet, and the branches of one alternate
with the branches of the other in cyclic order. The \emph{crossing
number} \(\crn(G)\) is the minimum number of crossings over all such
drawings. We call a drawing \emph{optimal} if it attains this minimum.

Write \(K_n\) for the complete graph on \(n\) vertices, \(E(G)\)
for the edge set of \(G\), and \(ij\) for the edge joining distinct
vertices \(i,j\). For \(F\subseteq E(K_n)\), the graph \(K_n-F\)
has all \(n\) vertices and edge set \(E(K_n)\setminus F\).
We use the convention \(\binom{a}{b}=0\) for nonnegative integers
\(a<b\).

\subsection{Deleting a matching}

A \emph{matching} is a set of edges no two of which share a vertex.
The two ends of a matching edge are \emph{mates}. A vertex with a
mate is \emph{covered}, and a vertex without one is \emph{uncovered}.
A \emph{perfect} matching covers every vertex. A matching of
\(t\) edges covers \(2t\) vertices, so \(0\le t\le\lfloor n/2\rfloor\)
in \(K_n\).

For a matching \(M\) in \(K_n\), the graph \(K_n-M\) is complete
multipartite. Each deleted edge gives a part of size two, and each
uncovered vertex gives a singleton part. Conversely, every complete
multipartite graph with parts of size at most two has this form.
Harborth's 1971 multipartite crossing-number conjecture asserts
that his general upper bound is exact for every complete multipartite
graph \cite[Eq.~(28)]{harborth}. For matching deletions, Mohar (2020)
gave the even-order upper bound and conjectured equality
\cite[Corollary~4 and Conjecture~5]{mohar}. Felsner (2026) gave the
odd-order upper bound and conjectured equality
\cite[Proposition~18 and Conjecture~13]{felsner}.
We prove the conjectures of Mohar and Felsner and establish
Harborth's conjecture for complete multipartite graphs with parts
of size at most two.

\begin{theorem}\label{thm:matching}
Let \(M\) be a matching of size \(t\) in \(K_n\), where \(n\ge1\), and
put \(k=\lfloor n/2\rfloor\). The crossing number of \(K_n-M\) is
\[
 \crn(K_n-M)=
 \begin{cases}
 \bigl(\binom{k}{2}-t\bigr)\binom{k-1}{2},&\text{if }n=2k,\\[3pt]
 \binom{k}{2}^{2}-t\binom{k}{2}+\binom{t}{2},&\text{if }n=2k+1.
 \end{cases}
\]
\end{theorem}

The specialization of Harborth's upper bound to these
graphs is given in Section~\ref{subsec:harborth}.

For the empty matching, \(t=0\), the theorem gives the
Harary--Hill formula \(\crn(K_n)=H(n)\), where
\(H(2k)=\binom{k}{2}\binom{k-1}{2}\) for \(k\ge1\) and
\(H(2k+1)=\binom{k}{2}^{2}\) for \(k\ge0\).
The conjecture appeared in Guy's work in 1960
\cite[Conjecture~2.17]{clancy} and in Harary and Hill's
paper in 1963 \cite{harary-hill}. OpenAI announced a proof
in 2026 \cite[Theorem~1.1]{openai}. Balko \cite[Theorem~1]{balko}
and Salazar \cite[Corollary~7]{salazar} give detailed expositions.
Schaefer and \v{S}tefankovi\v{c} proved that every drawing of \(K_n\)
has at least \(H(n)\) pairs of independent edges that cross an odd
number of times \cite[Theorem~1]{schaefer-stefankovic}. The independent-crossing lower bound needed in our
even-order matching proof is established directly
in Section~\ref{subsec:matching-odd}.

Table~\ref{tab:known-matching} collects previously settled cases
with \(t>0\).

\begin{table}[!htbp]
 \centering
 \small
 \renewcommand{\arraystretch}{1.2}
 \begin{tabular}{@{}llll@{}}
  \hline
  Order \(n\) & Matching size \(t\) & \(\crn(K_n-M)\) & References \\
  \hline
  \(5,6,7,8\) & \(1\) & \(0,2,6,15\) & Zheng et al.\ \cite{zheng}\\
  \(5,6\) & \(2\) & \(0,1\) & Felsner \cite[Table~1]{felsner}\\
  \(7\) & \(2,3\) & \(4,3\) & Felsner \cite[Table~1]{felsner}\\
  \(8\) & \(2,3\) & \(12,9\) & Felsner \cite[Table~1]{felsner}\\
  \(9\) & \(2,3,4\) & \(25,21,18\) & Felsner \cite[Table~1]{felsner}\\
  \(9,10,11,12\) & \(1\) & \(30,54,90,140\) & Ouyang et al.\ \cite[Table~1]{ouyang}\\
  \(13\) & \(1\) & \(210\) & \cite[Theorem~3.1]{ouyang} and \cite{zheng}\\
  \(2k\), \(k\ge2\) & \(1\) & \(H(2k)-\binom{k-1}{2}\)
     & Balko \cite[Corollary~8]{balko}\\
  \(2k\), \(k\ge2\) & \(k\) & \(6\binom{k}{4}\)
     & Balko \cite[Corollary~7]{balko}\\
  \hline
 \end{tabular}
 \caption{Previously known cases for deleting a matching of size \(t\)
 from \(K_n\). When a row lists several orders or matching sizes,
 the crossing numbers are listed in the same order.}
 \label{tab:known-matching}
\end{table}

In 2007, Zheng, Lin, Yang, and Cui conjectured the \(t=1\) case of
Theorem~\ref{thm:matching} and proved it for \(n\le8\) \cite{zheng}.
Ouyang, Wang, and Huang extended the
range to \(n\le12\) \cite[Theorem~3.4]{ouyang}. Chia and Lee
also obtained the values through order \(12\)
\cite[Section~2]{chia-lee}.

At order \(13\), substituting
\(H(12)=150\) and \(H(13)=225\) into Ouyang, Wang, and Huang's
lower bound gives
\((2H(12)+11(H(13)-5))/13=2720/13\)
\cite[Theorem~3.1]{ouyang}. This is strictly between \(209\)
and \(210\), so the integer crossing number is at least \(210\).
The upper bound of Zheng, Lin, Yang, and Cui is \(210\)
\cite{zheng}. Kang's unrefereed preprint also claims the
\(t=1\) formula for all orders \cite{kang}.

At order \(12\), Felsner et al.\ used the vertices and edges
of an icosahedron to draw \(K_{12}\) minus a perfect matching
with \(90\) crossings \cite[Section~3]{felsner-et-al}.
For the even-order families in the last two rows, the
Harary--Hill formula gives the hypothesis in the single-edge
result of Ouyang, Wang, and Huang \cite[Theorem~3.3]{ouyang}
and in Felsner's perfect-matching result \cite[Theorem~9]{felsner}.

\subsection{Deleting a Hamiltonian cycle}

For \(n\ge3\), let \(C_n\) denote a Hamiltonian cycle in \(K_n\).
Deleting its edges gives the complement
\(\overline{C_n}=K_n-E(C_n)\).
In their 1973 paper, Guy and Hill gave the upper bounds in
Theorem~\ref{thm:cycle}, proved equality for \(3\le n\le10\), and
conjectured equality for every \(n\ge3\) \cite{guy-hill}.
Guy had already reported the two formulas and the conjecture in 1972
\cite[pp.~121--122, Eqs.~(9) and~(10)]{guy-crossing}.
We prove the conjecture for every \(n\ge3\).

\begin{theorem}\label{thm:cycle}
For \(n\ge3\), let \(C_n\) be a Hamiltonian cycle in \(K_n\).
Then
\[
 \crn(\overline{C_n})=
 \begin{cases}
 (n-3)^2(n-5)^2/64,&\text{if }n\text{ is odd},\\[3pt]
 n(n-4)(n-6)^2/64,&\text{if }n\text{ is even}.
 \end{cases}
\]
\end{theorem}

Guy and Hill also gave a general lower bound
\cite[Theorem~2.23]{clancy}. Kane studied drawings of \(K_n\)
in which the edges of \(C_n\) are uncrossed \cite{kane}.
In such a drawing every crossing belongs to two edges of
\(\overline{C_n}\).

\subsection{Why the lower bounds use polynomials}\label{subsec:proof-overview}

To obtain a lower bound, we count pairs of edges that cross.
The use of algebra to study crossings goes back to Tutte
\cite{tutte}. Give each vertex \(i\) a distinct real label
\(\xi_i\) and consider unordered pairs of edges with four distinct
endpoints. Choose an order and directions for the two edges and use
the directed tangents to assign signs to their crossings. Retain the
pair if the sum of the signs is nonzero. Reversing one edge or
exchanging the edges negates the sum, so whether to retain the pair
is independent of these choices. Each retained pair gives at least
one crossing, and each crossing belongs to just one pair.

For a retained pair \(ij,h\ell\), directed from \(i\) to \(j\)
and from \(h\) to \(\ell\), we take the value
\(P(\xi_i,\xi_j,\xi_h,\xi_\ell)\) of a polynomial
\(P(x,u,y,v)\). This gives a linear evaluation map with one
coordinate for each retained pair. If the map is injective on a
space of polynomials, the dimension of that space is at most
the number of pairs.

We use two spaces of polynomials, both symmetric under swapping
the endpoints of either edge. Exchanging the two edges fixes the
polynomials in one space and negates those in the other. A signed
intersection identity based on \cite[Section~2]{openai} shows
that the evaluation images are orthogonal in the Euclidean inner
product after the coordinates of one image are multiplied by
nonzero factors. Scaling preserves dimension, and the orthogonal
images intersect only at zero, so their dimensions sum to at most
the number of coordinates. Once evaluation is injective on both
spaces, the sum of the polynomial dimensions bounds the number of
crossings from below.

Suppose a nonzero polynomial in one of the spaces vanishes on all
retained pairs. Choose such a polynomial \(P\) of least degree
in \(x\). Swapping variables can only fix or negate the value,
so \(P\) vanishes on a retained pair in every order and direction.
In the intersection identity a pair with four distinct endpoints
contributes zero because either \(P\) vanishes or the signed count
is zero. We choose tests at common endpoints to force
\(P(\xi_i,u,\xi_i,v)=0\) as a polynomial in \(u,v\) for every
\(i\).

The sum of the degrees of \(P\) in \(x,y\) is less than
\(n\), so each coefficient of \(P(x,u,x,v)\) in \(u,v\) has
degree less than \(n\) in \(x\). It vanishes at the \(n\) distinct
labels and is therefore identically zero. Thus \(x-y\) divides
\(P\), and swapping endpoints within the edges gives the other
factors \(x-v,u-y,u-v\).
Lemma~\ref{lem:division} gives divisibility by the product of all
four factors. Their product has degree two in \(x\), so it cannot
divide a nonzero polynomial of smaller degree. For degree at
least two, the quotient meets the original degree bounds and
keeps the symmetries of \(P\) and any required zeros at deleted
edges. It therefore lies in the same space. It also vanishes on
the retained pairs because the factors are nonzero there. Its
smaller degree in \(x\) contradicts the choice of \(P\).

For a matching at odd order, interpolation lets us prescribe the
test at one vertex and set it to zero at every other vertex. For
a deleted Hamiltonian cycle at odd order, the two sets of vertices
available to the two edges meet only at the vertex we wish to test.
At even order, the matching proof deletes one vertex and restores the remaining
missing edges to apply the odd-order bound. For a nonempty matching
it also deletes both ends of a matching edge to apply induction.
For a Hamiltonian cycle \(C_n\) at even order, the reduction
deletes one vertex and the edge joining its two neighbors on \(C_n\).

Section~\ref{sec:tools} develops the common algebraic
machinery. Section~\ref{sec:matching} establishes the
matching-deletion formula. Section~\ref{sec:cycle} proves the
formula for deleting a Hamiltonian cycle. We conclude with an
application to complements of paths.

\subsubsection*{Scope and independence of the proofs}

Our proofs extend the algebraic framework developed by
OpenAI \cite{openai,openai-bipartite}, including the
Harary--Hill argument expounded by Balko \cite{balko}.
We reproduce the necessary foundational arguments and
develop additional interpolation and reduction techniques
to accommodate deleted matchings and Hamiltonian cycles. Our proofs
are therefore self-contained and do not depend on any
results from any unrefereed preprints.

\section{Drawings and polynomial tests}\label{sec:tools}

A drawing is \emph{polygonal} if its edges consist of straight
segments. We use drawings in which each crossing lies in the
interior of a segment on each edge, so both tangents are defined.
To obtain such a drawing, first replace each crossing by a vertex
of degree four. This operation is called \emph{planarization}.
Each piece of an original edge has distinct endpoints because the
edge was a simple arc.
If several pieces have the same two ends, subdivide each of
them at its own new vertex. The result is a simple graph
embedded in the plane.

Apply the embedding form of F\'ary's theorem to each component
to make its edges straight while preserving the cyclic order at
every vertex \cite[proof of Theorem~5.1]{schaefer-book}.
Place the components in disjoint disks. Now take disjoint small
disks around the degree-four vertices introduced at crossings.
Each disk meets just the four segments at its center.
Join the two boundary points of each original edge by a chord.
The cyclic order at the vertex makes the endpoints of the two
chords alternate, so the chords cross once. Outside the disks,
each edge follows its pieces in their original order. Thus the
chords restore every crossing between the same two edges, in the
same order along both edges.

\begin{figure}[!htbp]
 \centering
 \begin{tikzpicture}[every node/.style={font=\small}]
   \foreach \offset/\stage in {0/0,5.9/1} {
     \begin{scope}[xshift=\offset cm]
       \coordinate (a) at (-1.06,0.92);
       \coordinate (b) at (1.06,0.92);
       \coordinate (v) at (0,-1.04);
       \draw[black!45,line width=0.5pt] (0,0) circle[radius=0.58];
       \draw[proof edge] (v) to[out=132,in=239] (225:0.58);
       \draw[proof edge] (v) to[out=48,in=301] (315:0.58);
       \draw[proof edge] (a)--(135:0.58);
       \draw[proof edge] (b)--(45:0.58);
       \ifnum\stage=0\relax
         \draw[proof highlight] (225:0.58)--(45:0.58);
         \draw[proof highlight] (315:0.58)--(135:0.58);
         \fill (0,0) circle[radius=1.4pt];
       \else
         \draw[proof highlight] (225:0.58)--(135:0.58);
         \draw[proof highlight] (315:0.58)--(45:0.58);
       \fi
       \node[proof vertex,label=above:\(a\)] at (a) {};
       \node[proof vertex,label=above:\(b\)] at (b) {};
       \node[proof vertex,label=below:\(v\)] at (v) {};
     \end{scope}
   }
   \draw[->,>=stealth,black!65] (1.54,0)--(4.36,0);
   \node[above] at (2.95,0) {Reconnect};
 \end{tikzpicture}
 \caption{Removing a crossing of \(va\) and \(vb\). Reconnect
 the four branches in the disk in adjacent pairs. Since both
 lower branches start at \(v\), the two arcs still connect \(v\)
 to \(a\) and to \(b\), respectively.\figureaidisclosure}
 \label{fig:uncrossing}
\end{figure}
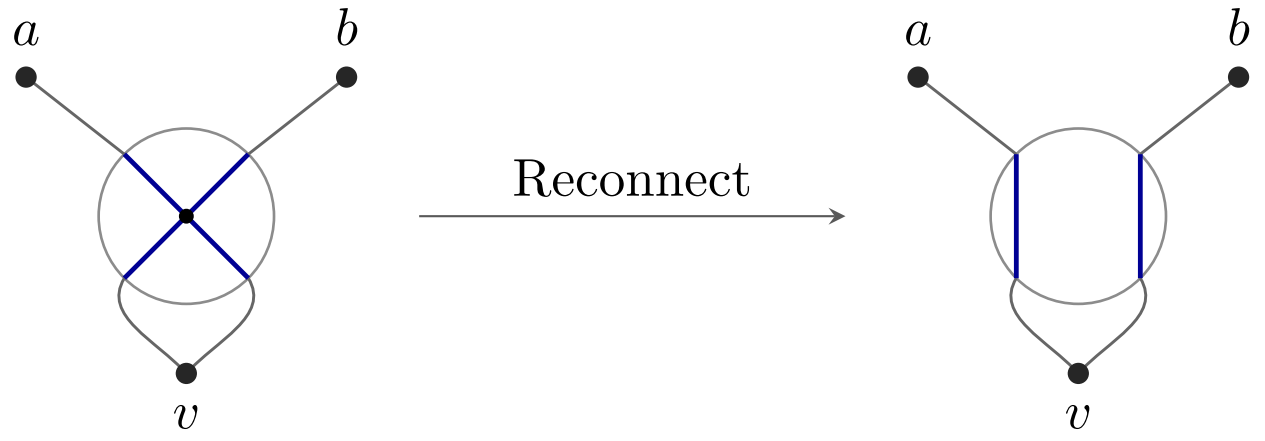

Two edges are \emph{independent} if they have no common endpoint.
Let \(I(D)\) count the crossings between independent edges in a
drawing \(D\). Every crossing in an optimal drawing is between
independent edges \cite[Chapter~1]{schaefer-book}. Indeed, suppose
two edges \(va,vb\) cross. Choose a small disk about one crossing
that meets just the two strands there. Join the portion of
\(va\) from \(v\) to the portion of \(vb\) leading to \(b\),
and join the other two portions to make an arc from \(v\) to
\(a\). These joins connect adjacent boundary points, so they
can be drawn disjointly (Figure~\ref{fig:uncrossing}).
Outside the disk both arcs use pieces of the old edges.
If an arc visits a point twice, that point came from a crossing
of \(va\) and \(vb\). Erase the portion between the two visits.
In a disk meeting just the two strands at that point, join the
remaining ends. Repeating this erases all self-intersections.
Every crossing of the new drawing comes from an old crossing
outside the first disk, so the crossing count is smaller.
This proves \(I(D)=\crn(G)\) for an optimal drawing \(D\).

\enlargethispage{2\baselineskip}
\begin{samepage}
\subsection{The signed intersection identity}

An oriented closed curve that crosses a simple closed curve
transversely enters its interior as often as it leaves. The
entries and exits have opposite intersection signs. For chains
along graph edges, the analogous cancellation needs a term for
each common vertex as well as for each crossing.
\par
\end{samepage}

Index the vertices of the drawing \(D\) by \(1,\ldots,n\) and
give each edge a reference direction. An \emph{edge chain}
is a real linear combination of these directed edges.
Write \([ij]\) for the edge directed from \(i\) to \(j\),
with \([ji]=-[ij]\). Set \([ij]=0\) when \(i=j\) or \(ij\)
is absent. The boundary of a present edge \([ij]\) is
\(e_j-e_i\), where \(e_i\) is the \(i\)th standard coordinate
vector of \(\mathbb R^n\). Extend the boundary map linearly.
The boundary coefficient at a vertex is the sum of the incoming
coefficients minus the sum of the outgoing ones. A
\emph{cycle chain} is an edge chain with zero boundary.

At a crossing of two reference edges \(e,f\), use the directed
tangents of \(e\) and \(f\), in that order, as the columns of a
determinant. Its sign is the sign of the crossing, and
\(J_{\mathrm{int}}(e,f)\) is the sum of these signs.
Set \(J_{\mathrm{int}}(e,e)=0\). For the vertex terms, choose
a first edge at each nonisolated vertex \(v\) and list the
incident edges counterclockwise from it. The break just before
the first edge is the \emph{cut} at \(v\).

For incident edges \(e\) and \(f\) at \(v\), let \(S_v(e,f)\)
equal \(1/2\) if \(e\) precedes \(f\), \(-1/2\) if \(f\)
precedes \(e\), and \(0\) if \(e=f\).
For an edge \(e\) incident with \(v\), let \(\epsilon_v(e)\) be \(1\)
if \(e\) points out of \(v\) and \(-1\) if it points into \(v\).
Set
\[
 J(e,f)=J_{\mathrm{int}}(e,f)+
  \sum_{v\text{ a common endpoint of }e,f}
         \epsilon_v(e)\epsilon_v(f)S_v(e,f).
\]
Extend \(J\) and \(J_{\mathrm{int}}\) bilinearly to chains.
Exchanging \(e\) and \(f\) negates the crossing signs and
\(S_v(e,f)\), so \(J\) is skew-symmetric. Reversing an
edge replaces its chain by its negative and therefore also
negates \(J\).

\begin{lemma}[Cycle identity]
\label{lem:cycles}
For any two cycle chains \(z\) and \(z'\), we have \(J(z,z')=0\).
\end{lemma}

\begin{proof}
In Balko's planarization argument \cite[Lemma~5]{balko},
each crossing becomes a vertex. We first verify that the cut
can be chosen freely when both chains have zero boundary.
For an edge \(e\) incident with \(v\), let \(z_e\) be its
coefficient in \(z\) and put \(z_v(e)=\epsilon_v(e)z_e\).
This is its coefficient measured outwards from \(v\).
Define \(z'_v(e)\) in the same way. The contribution at \(v\)
is \(\sum_{e,f}z_v(e)z'_v(f)S_v(e,f)\), over all incident
edges. The outward coefficients of each chain sum to zero
since their sum is the negative of the boundary coefficient.

Move the first edge \(h\) to the end of the list. For \(f\ne h\),
\(S_v(h,f)\) decreases by one. For \(e\ne h\), \(S_v(e,h)\)
increases by one. These are the only changes in the order.
The change in the local sum is therefore
\[
 -z_v(h)\sum_f z'_v(f)+z'_v(h)\sum_e z_v(e)=0.
\]
The \(h\) terms were included in both sums because they
cancel. Repeatedly moving the first edge to the end reaches
every cut, so the contribution is independent of the cut.

Replace each crossing by a vertex and subdivide pieces with the
same two ends as before. Give every piece of an edge \(e\) the
direction of \(e\) and its coefficients \(z_e,z'_e\). At a new
vertex the two pieces of each strand carry the same coefficient,
one in and one out, so both chains still have zero boundary.

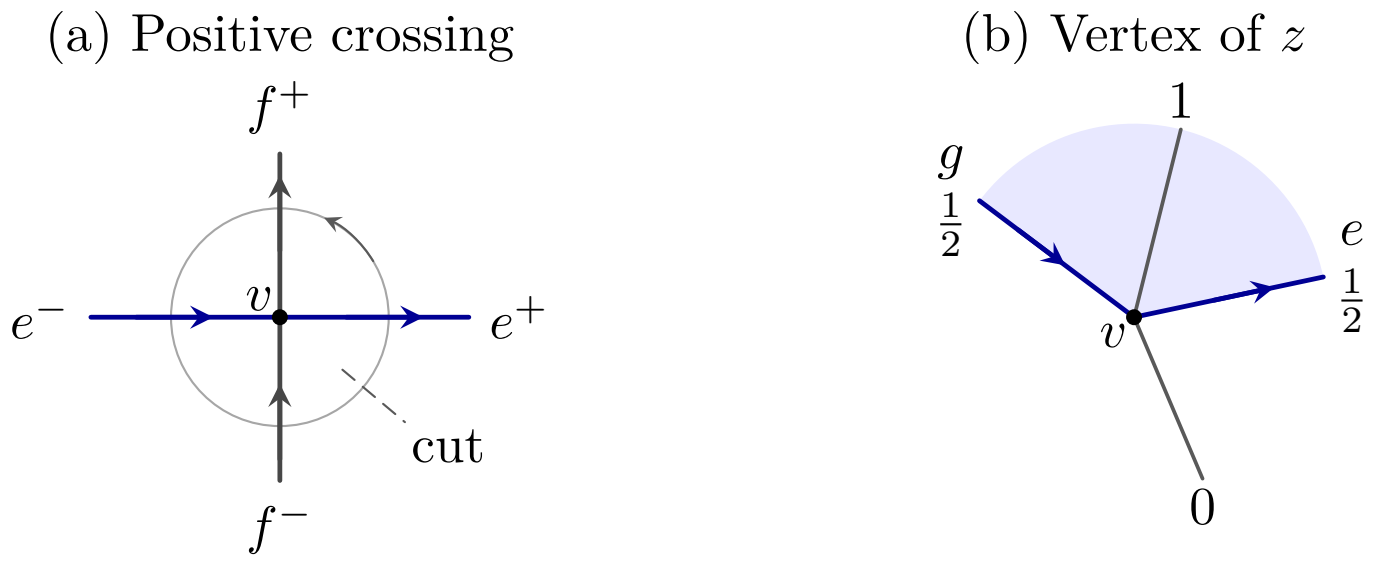
\begin{figure}[!htbp]
 \centering
 \begin{tikzpicture}[>=stealth,line cap=round,
     every node/.style={font=\small}]
   \node at (0,1.85) {(a) Positive crossing};
   \draw[black!35,line width=0.4pt] (0,0) circle[radius=0.72];
   \draw[->,black!65] (31:0.72) arc[start angle=31,end angle=66,radius=0.72];
   \draw[densely dashed,black!65] (-40:0.54)--(-40:1.08);
   \node[below right,inner sep=1pt] at (-40:1.08) {cut};
   \draw[blue!58!black,line width=0.9pt] (-1.25,0)--(1.25,0);
   \draw[->,blue!58!black,line width=0.9pt] (-0.95,0)--(-0.44,0);
   \draw[->,blue!58!black,line width=0.9pt] (0.44,0)--(0.95,0);
   \draw[black!72,line width=0.9pt] (0,-1.08)--(0,1.08);
   \draw[->,black!72,line width=0.9pt] (0,-0.94)--(0,-0.44);
   \draw[->,black!72,line width=0.9pt] (0,0.44)--(0,0.94);
   \node[left] at (-1.25,0) {\(e^-\)};
   \node[right] at (1.25,0) {\(e^+\)};
   \node[below] at (0,-1.08) {\(f^-\)};
   \node[above] at (0,1.08) {\(f^+\)};
   \fill (0,0) circle[radius=1.5pt];
   \node[above left,inner sep=1.1pt] at (0,0) {\(v\)};

   \begin{scope}[xshift=5.65cm]
     \node at (0,1.85) {(b) Vertex of \(z\)};
     \fill[blue!9] (0,0)--(12:1.28)
       arc[start angle=12,end angle=143,radius=1.28]--cycle;
     \draw[blue!58!black,line width=0.9pt] (143:1.28)--(0,0)--(12:1.28);
     \draw[->,blue!58!black,line width=0.9pt] (143:0.96)--(143:0.57);
     \draw[->,blue!58!black,line width=0.9pt] (12:0.54)--(12:0.95);
     \draw[black!65,line width=0.7pt] (0,0)--(76:1.28);
     \draw[black!65,line width=0.7pt] (0,0)--(-67:1.16);
     \node[left,align=center,inner sep=2pt] at (143:1.28) {\(g\)\\[1pt]\(\frac12\)};
     \node[right,align=center,inner sep=2pt] at (12:1.28) {\(e\)\\[1pt]\(\frac12\)};
     \node[above,inner sep=2pt] at (76:1.28) {\(1\)};
     \node[below,inner sep=2pt] at (-67:1.16) {\(0\)};
     \fill (0,0) circle[radius=1.5pt];
     \node[below left,inner sep=1.1pt] at (0,0) {\(v\)};
   \end{scope}
 \end{tikzpicture}
 \caption{Local terms in the cycle identity. (a) For a positive
 crossing, the outgoing branches are \(e^+,f^+\) and the incoming
 branches are \(e^-,f^-\). The cut gives the order shown.
 (b) The shaded sector lies inside the cycle \(z\), which
 arrives along \(g\) and leaves along \(e\). With the cut just
 before \(e\), each number is the multiplier
 \(S_v(e,f)-S_v(g,f)\) for the branch \(f\).\figureaidisclosure}
 \label{fig:cycle-local}
\end{figure}

\begin{samepage}
Let \(v\) be the vertex replacing a crossing of edges \(e,f\).
Write \(e^+,e^-\) for the outgoing and incoming branches of
\(e\), and \(f^+,f^-\) for those of \(f\). At a positive crossing,
the cut just before \(e^+\) gives the order \(e^+,f^+,e^-,f^-\)
(Figure~\ref{fig:cycle-local}(a)). In the local sum, the two
branches of \(e\) have outward coefficients \(z_e,-z_e\), and
those of \(f\) have coefficients \(z'_f,-z'_f\) in the second
chain. The coefficient of \(z_ez'_f\) is
\[
 \begin{aligned}
 &S_v(e^+,f^+)-S_v(e^+,f^-)-S_v(e^-,f^+)+S_v(e^-,f^-)\\
 &\hspace{2em}=\tfrac12-\tfrac12+\tfrac12+\tfrac12=1.
 \end{aligned}
\]
At a negative crossing \(f^+\) and \(f^-\) switch places,
which negates this coefficient. Skew-symmetry gives the
opposite coefficient for \(z_fz'_e\). The two off-diagonal
terms from the same strand cancel because \(S_v\) is
skew-symmetric. Thus the vertex term at a crossing of sign
\(\sigma\) is \(\sigma(z_ez'_f-z_fz'_e)\), the contribution
of that crossing to \(J_{\mathrm{int}}(z,z')\).
\par
\end{samepage}

At a degree-two vertex \(w\) inserted to subdivide a parallel edge,
let \(e_1\) be the incoming piece of the original edge \(e\) and
\(e_2\) the outgoing piece. The diagonal terms are zero.
Since \(S_w(e_2,e_1)=-S_w(e_1,e_2)\), the off-diagonal terms give
\[
 (-z_e)z'_eS_w(e_1,e_2)+z_e(-z'_e)S_w(e_2,e_1)=0.
\]
At each original vertex, the incident branches have the order
and coefficients used in \(J\). Thus \(J(z,z')\) is the sum of
vertex terms in the plane graph.

Choose a spanning tree in each component of the plane graph.
For each edge outside this forest, the tree path between its
ends completes it to a simple cycle. Orient the cycle along the
edge and subtract it from \(z\) with the coefficient of that
edge. This cancels that coefficient and affects only forest
edges besides it. After doing this for every edge outside the
forest, the remaining chain is supported on the forest and has
zero boundary. At a leaf its only incident edge must have
coefficient zero. Delete that leaf and edge and repeat. The
remaining chain is zero, so \(z\) was a linear combination of
simple cycle chains.

By linearity it suffices to take \(z\) to be a simple cycle,
oriented with its interior on the left. At a vertex \(v\) of
the cycle, let \(e\) be its outgoing edge and \(g\) its incoming
edge. The cut just before \(e\) puts the interior branches
strictly between \(e\) and \(g\). The outward coefficients
of \(z\) are \(1\) on \(e\) and \(-1\) on \(g\), so the
multiplier of \(z'_v(f)\) is \(S_v(e,f)-S_v(g,f)\).
For an interior branch the difference is \(1/2-(-1/2)=1\).
For \(f=e\) or \(f=g\), one of the two terms is zero and
the difference is \(1/2\). After \(g\), both terms are \(1/2\)
and the difference is zero (Figure~\ref{fig:cycle-local}(b)).

The two halves on a cycle edge cancel because the outward
coefficients of \(z'\) at its ends are opposite. Now sum the
outward coefficients at both ends of every edge whose interior
lies inside the cycle. This sum is zero, edge by edge. At a
vertex strictly inside the cycle, the sum includes all incident
edges, and their outward coefficients sum to zero by the boundary
equation. What remains is the sum over the interior spokes at
vertices of the cycle. This sum is also zero, proving \(J(z,z')=0\).
\end{proof}

\subsection{From edge chains to polynomials}\label{subsec:polynomials}

To use the cycle identity with polynomial values as edge
coefficients, we need weights that make the coefficients balance
at every vertex. Give the vertices distinct real labels
\(\xi_1,\ldots,\xi_n\). For a vertex set \(U\), put
\[
 p_U(X)=\prod_{i\in U}(X-\xi_i),
 \qquad
 w_i^U=\frac1{p_U'(\xi_i)}\quad (i\in U).
\]
The empty product is \(1\), and the prime denotes the derivative
in \(X\). At \(X=\xi_i\), only the term obtained by differentiating
\(X-\xi_i\) survives, so
\(p_U'(\xi_i)=\prod_{j\in U\setminus\{i\}}(\xi_i-\xi_j)\ne0\).
Write \(w_i\) for the weight on the full vertex set.
If \(|U|\ge2\) and \(f\) has degree at most \(|U|-2\), then
\begin{equation}\label{eq:lagrange}
 \sum_{i\in U}w_i^U f(\xi_i)=0
\end{equation}
Indeed, the polynomial
\(L_i(X)=w_i^U\prod_{j\in U\setminus\{i\}}(X-\xi_j)\)
is \(1\) at \(\xi_i\) and \(0\) at the other labels.
Thus \(\sum_{i\in U} f(\xi_i)L_i(X)\) agrees with \(f(X)\)
at the \(|U|\) distinct labels. Their difference has degree
at most \(|U|-1\), so the polynomials agree identically.
Comparing coefficients of \(X^{|U|-1}\) gives
\eqref{eq:lagrange}, since \(L_i\) has leading coefficient
\(w_i^U\) and \(f\) has degree at most \(|U|-2\).

The same weight rule applies to any list of distinct labels.
For \(0,1,2\), the weights are \(1/2,-1,1/2\), and
\eqref{eq:lagrange} reads \(\frac12 f(0)-f(1)+\frac12 f(2)=0\)
for every affine \(f\).

For nonnegative integers \(a,b\), let \(\mathcal P_{a,b}\) consist
of the real polynomials of degree at most \(a\) in the first
variable and at most \(b\) in the second. We take degrees
one variable at a time, with polynomial coefficients in the
remaining variables.

A \emph{missing edge} is a pair of distinct vertices with no
edge between them. A bivariate polynomial vanishes on a vertex
pair if it gives zero at the two labels in either order. For a
four-variable polynomial \(\Psi(x,u,y,v)\), vanishing on a vertex
pair in \((x,u)\) means that either order of those two labels
gives the zero polynomial in \(y,v\). Vanishing in \((y,v)\)
is defined in the same way. A swap within a pair interchanges
its two variables. Exchanging the pairs sends \(P(x,u,y,v)\)
to \(P(y,v,x,u)\). A polynomial is \emph{symmetric} under
a swap if the swap fixes it and \emph{antisymmetric} if the
swap negates it.

For finite-dimensional spaces \(A,B\) of bivariate polynomials,
write \(A\otimes B\) for the span of the products \(a(x,u)b(y,v)\)
with \(a\in A\) and \(b\in B\). If \((a_i)\) and \((b_j)\)
are bases, the products \(a_i b_j\) span \(A\otimes B\).
To check independence, collect a zero linear combination as
\(\sum_j c_j(x,u)b_j(y,v)=0\), with \(c_j\in A\).
For each fixed \(x,u\), independence of the \(b_j\) gives
\(c_j(x,u)=0\) for every \(j\). Each \(c_j\) is therefore the
zero polynomial, and independence of the \(a_i\) makes every
original scalar coefficient zero.

Suppose linear conditions on the first pair define
\(A_0\subseteq A\), and conditions on the second define
\(B_0\subseteq B\). In the expansion \(\sum_j c_j b_j\),
a condition on \(x,u\) acts only on the \(c_j\). For example,
substituting \(x=\xi_i,u=\xi_h\) gives
\(\sum_j c_j(\xi_i,\xi_h)b_j(y,v)\), which vanishes exactly
when every \(c_j(\xi_i,\xi_h)\) is zero. A symmetry condition
uses the same argument with \(c_j(x,u)-c_j(u,x)\).
Thus each coefficient must satisfy the first-pair conditions
and lie in \(A_0\). Collecting terms in a basis of
\(A_0\) then gives coefficients in \(B\), which must lie in
\(B_0\) by the conditions on \(y,v\). Conversely each product
from \(A_0\) and \(B_0\) satisfies both sets of conditions,
and the conditions are linear. Thus the restricted space is
\(A_0\otimes B_0\).

For an integer \(d\ge0\), write \(\mathcal S_d\) for the subspace of
\(\mathcal P_{d,d}\) fixed by exchanging the variables. A basis
consists of \(x^j u^j\) for \(0\le j\le d\) and
\(x^j u^\ell+x^\ell u^j\) for \(0\le j<\ell\le d\).
For example, \(\mathcal S_1\) has basis \(1,x+u,xu\).
Symmetry makes the coefficients of exchanged monomials equal.
The basis has one element for each fixed monomial and one for
each exchanged pair, with disjoint monomial supports. Hence
\(\dim\mathcal S_d=(d+1)+\binom{d+1}{2}=\binom{d+2}{2}\).
Expanding in monomials puts any polynomial of degree at most
\(d\) in each of \(x,u,y,v\) in
\(\mathcal P_{d,d}\otimes\mathcal P_{d,d}\). Requiring symmetry
in both pairs then puts it in \(\mathcal S_d\otimes\mathcal S_d\).

The weights in \eqref{eq:lagrange} turn each factor of a
polynomial test into a cycle chain. Vanishing at missing edges
lets us include those vertex pairs in the weighted sums.

\begin{lemma}\label{lem:polynomial-test}
Let \(U,W\) be vertex sets of size at least two, which may
intersect. Suppose \(\Psi(x,u,y,v)\) has degree at most
\(|U|-2\) in each of \(x,u\) and at most \(|W|-2\) in each
of \(y,v\). Suppose also that it
vanishes on the missing edges within \(U\) in the first pair
and on those within \(W\) in the second pair. Then
\begin{equation}\label{eq:cycles}
 \sum_{i,j\in U}\sum_{h,\ell\in W}
 w_i^Uw_j^Uw_h^Ww_\ell^W J([ij],[h\ell])\,
 \Psi(\xi_i,\xi_j,\xi_h,\xi_\ell)=0.
\end{equation}
\end{lemma}

\begin{proof}
The identity is linear in \(\Psi\), and the degree and
vanishing conditions act separately on its two pairs.
The product-space argument therefore reduces the proof to
\(\Psi=A(x,u)B(y,v)\), with the required degrees and zeros in
each factor. Write \(z_A=\sum_{i,j\in U} w_i^Uw_j^U
A(\xi_i,\xi_j)[ij]\). At \(h\in U\), a term ending at \(h\)
gives its coefficient and a term starting there gives the
negative of its coefficient. We may include missing edges in
either sum because \(A\) vanishes there. The two diagonal terms
cancel. Thus the boundary coefficient at \(h\) is
\[
 w_h^U\left(\sum_{i\in U}w_i^U A(\xi_i,\xi_h)
             -\sum_{j\in U}w_j^U A(\xi_h,\xi_j)\right)=0.
\]
Each sum is zero by \eqref{eq:lagrange}, since fixing
one variable of \(A\) leaves a polynomial of degree at most
\(|U|-2\). The boundary is also zero outside \(U\), since
both ends of each edge in \(z_A\) belong to \(U\). The same
calculation gives a cycle chain \(z_B\) from \(B\) on \(W\).
By bilinearity, the left-hand side of \eqref{eq:cycles} is
\(J(z_A,z_B)\), which is zero by Lemma~\ref{lem:cycles}.
\end{proof}

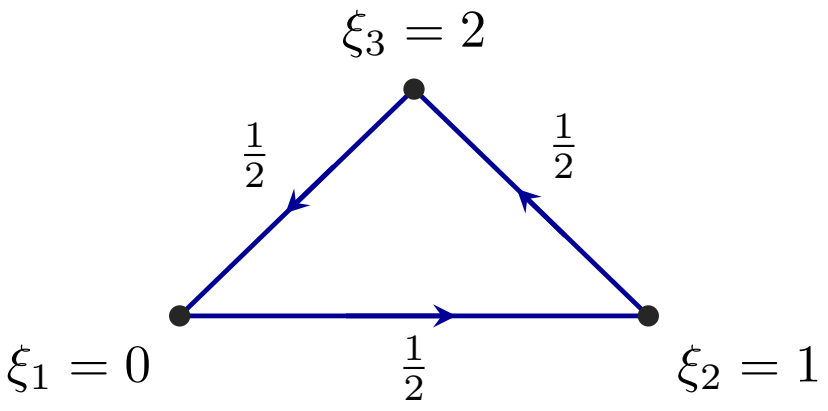
\begin{figure}[!htbp]
 \centering
 \begin{tikzpicture}[every node/.style={font=\small},>=stealth]
   \coordinate (a) at (-1.55,0);
   \coordinate (b) at (1.55,0);
   \coordinate (c) at (0,1.5);
   \draw[proof highlight] (a)--(b)--(c)--cycle;
   \draw[proof highlight,->] (-0.45,0)--(0.28,0);
   \draw[proof highlight,->] (1.00,0.53)--(0.68,0.84);
   \draw[proof highlight,->] (-0.53,0.99)--(-0.85,0.68);
   \node[below] at (0,0) {\(\tfrac12\)};
   \path (b)--(c) node[pos=0.52,above right] {\(\tfrac12\)};
   \path (c)--(a) node[pos=0.52,above left] {\(\tfrac12\)};
   \node[proof vertex,label={below left:\(\xi_1=0\)}] at (a) {};
   \node[proof vertex,label={below right:\(\xi_2=1\)}] at (b) {};
   \node[proof vertex,label={above:\(\xi_3=2\)}] at (c) {};
 \end{tikzpicture}
 \caption{The chain for \(A(x,u)=x\) on a triangle. The number
 next to each arrow is the coefficient in that direction.
 The incoming and outgoing coefficients agree at every vertex.\figureaidisclosure}
 \label{fig:weighted-triangle}
\end{figure}

For example, take \(A(x,u)=x\) on a triangle with labels
\(\xi_1=0,\xi_2=1,\xi_3=2\). Combining the two orientations
of an edge gives coefficient \(w_i^Uw_j^U(\xi_i-\xi_j)\)
on \([ij]\). For example, \([12]\) has coefficient
\(\frac12(-1)(0-1)=\frac12\). The edges \([23]\) and \([31]\)
also have coefficient \(1/2\) (Figure~\ref{fig:weighted-triangle}).
At each vertex the incoming and outgoing halves balance.

\subsection{Tests on an ordered list of neighbors}

Fixing the cut at a vertex puts its neighbor labels in an
ordered list. The values of the labels determine the weights,
and their positions determine the signs of the vertex terms.

For a list \(\mathbf s=(s_1,\ldots,s_N)\) of distinct real labels in
a prescribed order, write \(\lambda_p=\prod_{q\ne p}(s_p-s_q)^{-1}\)
for its interpolation weights. As in the vertex term, put
\(S(p,q)=1/2\) when \(p<q\), \(S(p,q)=-1/2\) when \(p>q\),
and \(S(p,p)=0\). Define
\[
 L_{\mathbf s}(A,B)=\sum_{p,q=1}^N
 \lambda_p\lambda_q S(p,q)(s_p-s_q)A(s_p,s_q)B(s_p,s_q).
\]
When \(p\) and \(q\) are exchanged, both \(S(p,q)\) and
\(s_p-s_q\) change sign, so their product is fixed. If one
of \(A,B\) is symmetric and the other antisymmetric under
interchange of their variables, their product changes sign.
The terms at \((p,q)\) and \((q,p)\) cancel. The diagonal
terms have \(s_p-s_q=0\), so \(L_{\mathbf s}(A,B)=0\)
for these two opposite symmetries.

\begin{lemma}\label{lem:order}
Let \(A\) be a bivariate polynomial, and let \(\mathbf s\) have \(N\)
distinct labels.
\begin{enumerate}
 \item If \(N=2r\), where \(r\ge2\), then \(A=0\) whenever
 \(A\in\mathcal P_{r-2,r-2}\) and \(L_{\mathbf s}(A,B)=0\) for every
 \(B\in\mathcal P_{r-1,r-1}\).
 \item If \(N=2r+1\), where \(r\ge1\), then \(A=0\) whenever
 \(A\in\mathcal P_{r-1,r-1}\) and \(L_{\mathbf s}(A,B)=0\) for every
 \(B\in\mathcal P_{r-1,r-1}\).
\end{enumerate}
\end{lemma}

\begin{proof}
Balko proved Part~1 \cite[Lemma~4]{balko}. Part~2 restates
the nonsingularity assertion in the complete bipartite proof
\cite[Lemma~4.2(iii)]{openai-bipartite} in our notation.
In both parts, weighted cancellation reduces the sum to two
triangles of label pairs. Put \(m=N-r\), so \(m=r\) for even
\(N\) and \(m=r+1\) for odd \(N\). Take \(B\) in
\(\mathcal P_{r-1,m-2}\), which is within the stated test
space. Both sets of hypotheses also put \(A\) in
\(\mathcal P_{r-1,m-2}\).

For fixed \(p\), the degree of \((s_p-y)A(s_p,y)B(s_p,y)\)
in \(y\) is at most \(1+2(m-2)=2m-3\le N-2\).
The last inequality uses \(m\le r+1\) and \(N=m+r\).
Applying \eqref{eq:lagrange} gives
\[
 \sum_{q=1}^{N}\lambda_q(s_p-s_q)A(s_p,s_q)B(s_p,s_q)=0.
\]
Adding a constant to row \(p\) of \((S(p,q))\) changes
\(L_{\mathbf s}\) by that constant times \(\lambda_p\)
times this zero sum. In the first \(m\) rows, subtract
\(1/2\), leaving \(-1\) for \(q<p\) and \(0\) for \(q>p\).
In the last \(r\) rows, add \(1/2\), leaving \(1\) for
\(p<q\) and \(0\) for \(p>q\). The diagonal terms still
vanish because \(s_p-s_q=0\). The only contributing
entries are in the two triangles
\begin{equation}\label{eq:triangles}
 \{(p,q)\colon 1\le q<p\le m\}
 \qquad\text{and}\qquad
 \{(p,q)\colon m<p<q\le N\}.
\end{equation}
Mark the points \((s_p,s_q)\) in these triangles as in
Figure~\ref{fig:triangles}. The same arrangement occurs in
the complete bipartite proof
\cite[Lemmas~4.1 and~4.2]{openai-bipartite}.

For \(N=2r\), the marked points are those of Balko's
interpolation lemma \cite[Lemma~3]{balko}. We prove its two
degree cases by induction on \(r\). Transposing the grid
turns the first triangle into an upper triangle and the
second into a lower triangle. Putting the second block of
labels first restores the original pattern, with the order
inside each block preserved. Transposition also interchanges
the two degree bounds, so at each \(r\) it suffices to prove
that a polynomial in \(\mathcal P_{r-1,r-2}\) vanishing
on the marked points is zero. For \(r=2\), such a polynomial
is affine in \(x\) and independent of \(y\). The two points
\((s_2,s_1),(s_3,s_4)\) give distinct roots \(s_2,s_3\),
so it is zero.

Let \(r\ge3\), and suppose \(F\in\mathcal P_{r-1,r-2}\)
vanishes at the marked points. Row \(r\) has marks in columns
\(1,\ldots,r-1\), and row \(r+1\) has marks in columns
\(r+2,\ldots,2r\). Thus \(F(s_r,y)\) and \(F(s_{r+1},y)\)
each vanish at \(r-1\) distinct points and have degree at
most \(r-2\).
Both polynomials are zero, so
\[
 F(x,y)=(x-s_r)(x-s_{r+1})G(x,y),\qquad
 G\in\mathcal P_{r-3,r-2}.
\]
Indeed, evaluation at \(x=s_r\) gives the remainder on division
by \(x-s_r\). The quotient still vanishes at \(x=s_{r+1}\)
because \(s_{r+1}-s_r\ne0\), giving the second factor.

\begin{samepage}
Every marked column in the first triangle is at most \(r-1\),
and every marked column in the second is at least \(r+2\).
Deleting \(s_r,s_{r+1}\) therefore removes the two marked rows
and leaves the even configuration on \(2(r-1)\) labels.
Both factors in \(x\) are nonzero at the remaining marks,
so \(G\) vanishes there. Its space \(\mathcal P_{r-3,r-2}\)
is the degree case \(\mathcal P_{(r-1)-2,(r-1)-1}\) at
\(r-1\). The induction hypothesis in that degree case gives
\(G=0\) and hence \(F=0\).
\par
\end{samepage}

For \(N=2r+1\), suppose \(F\in\mathcal P_{r-1,r-1}\) vanishes at
all the marked points. When \(r=1\), \(F\) is constant and
vanishes at \((s_2,s_1)\), so \(F=0\). For \(r\ge2\), the extra row
\(p=r+1\) gives
\[
 F(s_{r+1},s_q)=0\qquad (1\le q\le r).
\]
The polynomial \(F(s_{r+1},y)\) has degree at most \(r-1\)
and \(r\) distinct roots, so it is zero. This is also the
remainder on division by \(x-s_{r+1}\) in \(x\). Thus
\[
 F(x,y)=(x-s_{r+1})G(x,y),\qquad G\in\mathcal P_{r-2,r-1}.
\]
In the odd grid, the marked columns of the first triangle
stop at \(r\), and those of the second are greater than
\(r+1\). Thus deleting \(s_{r+1}\) removes only the last
marked row of the first triangle. Renumbering the surviving
marks gives the even triangles on the \(2r\) labels
\(s_1,\ldots,s_r,s_{r+2},\ldots,s_{2r+1}\)
(Figure~\ref{fig:triangles}). The factor \(x-s_{r+1}\) is nonzero
at the remaining points, so \(G\) vanishes there. The already
proved even result for \(\mathcal P_{r-2,r-1}\) gives \(G=0\)
and hence \(F=0\).

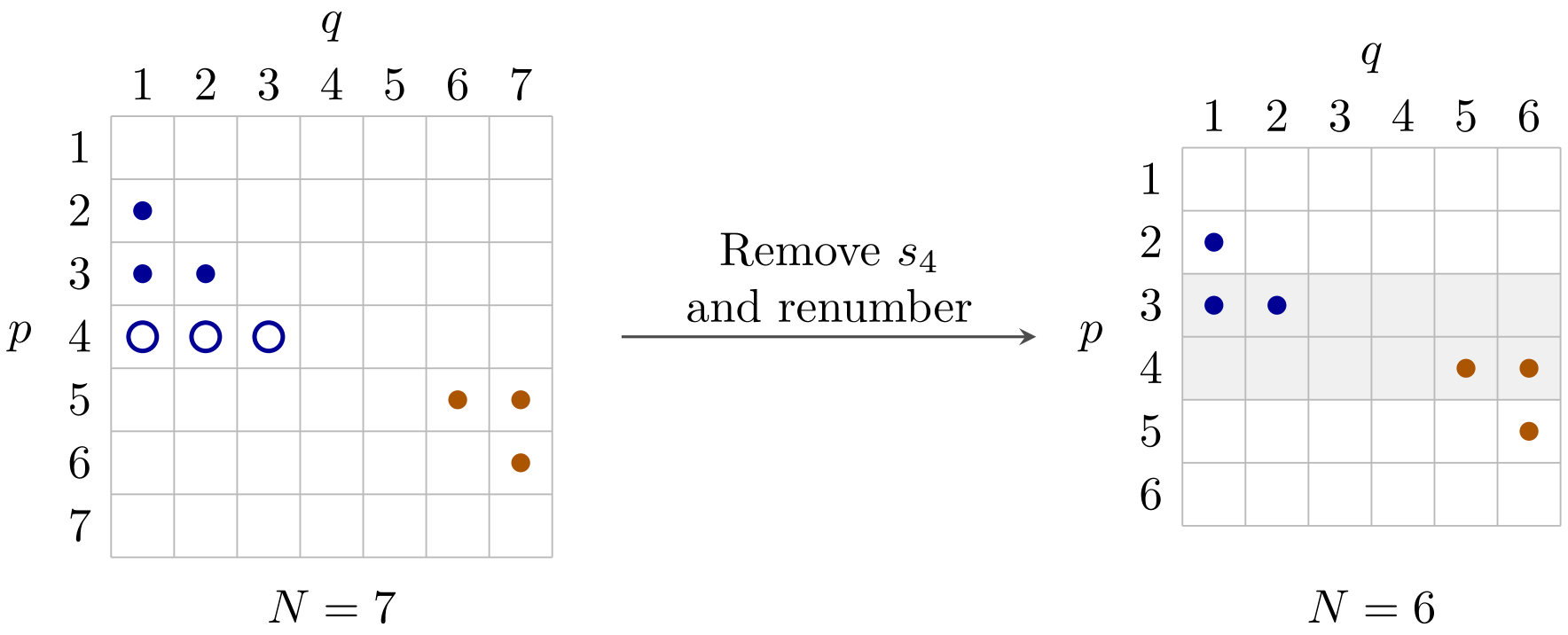
\begin{figure}[!htbp]
 \centering
 \begin{tikzpicture}[x=0.47cm,y=-0.47cm,>=stealth,
     every node/.style={font=\small},grid line/.style={black!27,line width=0.35pt}]
   \foreach \t in {0.5,1.5,...,7.5} {
     \draw[grid line] (\t,0.5)--(\t,7.5);
     \draw[grid line] (0.5,\t)--(7.5,\t);
   }
   \foreach \t in {1,...,7} {
     \node at (\t,0) {\(\t\)};
     \node at (0,\t) {\(\t\)};
   }
   \node at (4,-0.92) {\(q\)};
   \node at (-0.95,4) {\(p\)};
   \node at (4,8.28) {\(N=7\)};
   \foreach \p/\q in {2/1,3/1,3/2}
     \fill[proofblue] (\q,\p) circle[radius=2pt];
   \foreach \p/\q in {5/6,5/7,6/7}
     \fill[prooforange] (\q,\p) circle[radius=2pt];
   \foreach \q in {1,2,3}
     \draw[proofblue,line width=0.95pt] (\q,4) circle[radius=3pt];

   \draw[->,black!70,line width=0.6pt] (8.60,4)--(15.18,4);
   \node[align=center,above,inner sep=3pt] at (11.9,4)
     {Remove \(s_4\)\\and renumber};

   \begin{scope}[shift={(17,0.5)}]
     \fill[black!6] (0.5,2.5) rectangle (6.5,4.5);
     \foreach \t in {0.5,1.5,...,6.5} {
       \draw[grid line] (\t,0.5)--(\t,6.5);
       \draw[grid line] (0.5,\t)--(6.5,\t);
     }
     \foreach \t in {1,...,6} {
       \node at (\t,0) {\(\t\)};
       \node at (0,\t) {\(\t\)};
     }
     \node at (3.5,-0.92) {\(q\)};
     \node at (-0.95,3.5) {\(p\)};
     \node at (3.5,7.78) {\(N=6\)};
     \foreach \p/\q in {2/1,3/1,3/2}
       \fill[proofblue] (\q,\p) circle[radius=2pt];
     \foreach \p/\q in {4/5,4/6,5/6}
       \fill[prooforange] (\q,\p) circle[radius=2pt];
   \end{scope}
 \end{tikzpicture}
 \caption{The point \((s_p,s_q)\) occupies row \(p\), column \(q\).
 After shifting the rows, the marks below the diagonal have
 coefficient \(-1\), and those above have coefficient \(1\).
 A polynomial in \(\mathcal P_{2,2}\) that vanishes at the
 three circles in row \(4\) has the factor \(x-s_4\).
 Removing row and column \(4\) leaves the even grid on the
 right. The shaded rows are the two central rows of the
 even argument.\figureaidisclosure}
 \label{fig:triangles}
\end{figure}

\begin{samepage}
In either parity, evaluation at the marks is injective
on \(\mathcal P_{r-1,m-2}\). The two triangles give
\(\binom m2+\binom r2\) marks. This is \(r(r-1)\) when
\(m=r\) and \(r^2\) when \(m=r+1\). Both counts equal
\(r(m-1)\), the number of monomials in a basis of
\(\mathcal P_{r-1,m-2}\). The evaluation map has equal
domain and target dimensions, so it is also surjective.
\par
\end{samepage}

For any mark \((s_p,s_q)\), take \(B\) equal to \(1\) there
and zero at the other marks. The reduced sum is then just
\(\pm\lambda_p\lambda_q(s_p-s_q)A(s_p,s_q)\).
Its multiplier is nonzero, so \(L_{\mathbf s}(A,B)=0\) forces
\(A(s_p,s_q)=0\). This holds at every mark, and injectivity
gives \(A=0\).
\end{proof}

\subsection{Crossing pairs and division by endpoint differences}

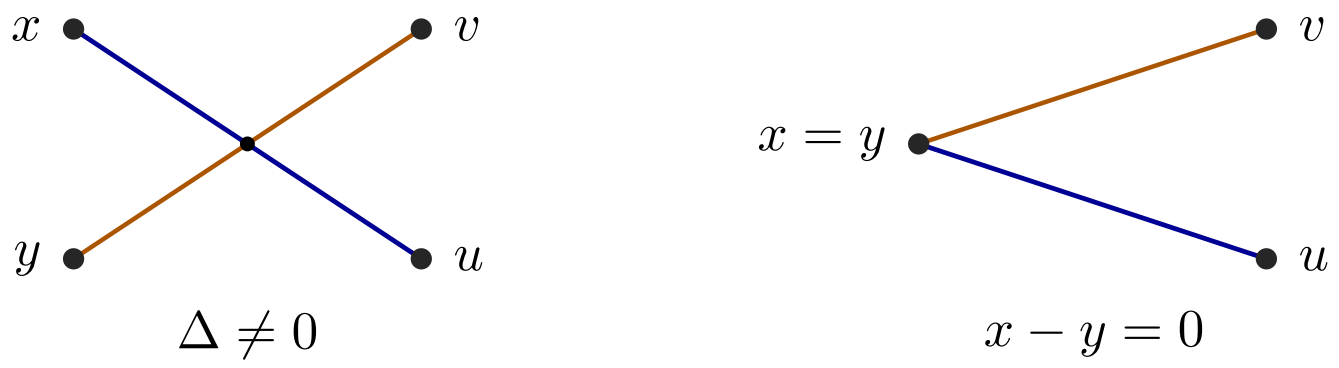
\begin{figure}[!htbp]
 \centering
 \begin{tikzpicture}[every node/.style={font=\small}]
   \draw[proof highlight] (-1.15,0.76)--(1.15,-0.76);
   \draw[proof edge,draw=prooforange,line width=0.85pt] (-1.15,-0.76)--(1.15,0.76);
   \node[proof vertex,label=left:\(x\)] at (-1.15,0.76) {};
   \node[proof vertex,label=right:\(u\)] at (1.15,-0.76) {};
   \node[proof vertex,label=left:\(y\)] at (-1.15,-0.76) {};
   \node[proof vertex,label=right:\(v\)] at (1.15,0.76) {};
   \fill (0,0) circle[radius=1.4pt];
   \node at (0,-1.26) {\(\Delta\ne0\)};
   \begin{scope}[xshift=5.6cm]
     \draw[proof highlight] (-1.16,0)--(1.14,-0.76);
     \draw[proof edge,draw=prooforange,line width=0.85pt] (-1.16,0)--(1.14,0.76);
     \node[proof vertex,label={left:\(x=y\)}] at (-1.16,0) {};
     \node[proof vertex,label=right:\(u\)] at (1.14,-0.76) {};
     \node[proof vertex,label=right:\(v\)] at (1.14,0.76) {};
     \node at (0,-1.26) {\(x-y=0\)};
   \end{scope}
 \end{tikzpicture}
 \caption{An evaluation uses \(x,u\) on one edge and \(y,v\)
 on the other. The four labels on the left are distinct, so
 \(\Delta\ne0\). On the right, the shared endpoint gives the
 zero factor \(x-y\).\figureaidisclosure}
 \label{fig:endpoint-evaluation}
\end{figure}

For edges with label pairs \((x,u)\) and \((y,v)\), take the
product of the four differences between the pairs,
\[
 \Delta=(x-y)(x-v)(u-y)(u-v).
\]
This product is zero if the edges share an endpoint and
nonzero if they are independent (Figure~\ref{fig:endpoint-evaluation}).
Swapping within either pair permutes the factors. Exchanging
the pairs reverses the signs of all four differences, so
\(\Delta\) is fixed by both kinds of swap.

For independent edges the vertex sum in \(J\) is empty, so
\(J\) is their signed crossing count. In a fixed drawing \(D\),
let \(\mathcal T\) consist of the unordered pairs of independent
edges with \(J\ne0\). Since reversing an edge or exchanging
the edges only negates \(J\), this condition is well defined.
Each pair in \(\mathcal T\) contributes at least one crossing
to \(I(D)\), and each crossing belongs to just one pair.
Thus \(|\mathcal T|\le I(D)\).

Order the two edges of each \(\tau\in\mathcal T\), and give
each a direction. For the chosen ordered pair \([ij],[h\ell]\),
put
\[
 E(P)_\tau=P(\xi_i,\xi_j,\xi_h,\xi_\ell).
\]
This evaluation map \(E\) is linear. Write \(E(\mathcal U)\)
for the image of a
polynomial space \(\mathcal U\) in the coordinate space
\(\mathbb R^{\mathcal T}\). For polynomials symmetric within
each pair, reversing an edge fixes the value. For polynomials
also symmetric or antisymmetric under pair exchange, exchanging
the edges fixes or negates the value. Hence \(E(P)=0\) for
these polynomials means that the value is zero in every order
and direction.

Use one symmetric and one antisymmetric polynomial under
pair exchange in the identity \eqref{eq:cycles}. The two
orders of the edges then contribute equal terms, since the
antisymmetric factor and \(J\) both change sign. The resulting
sum gives an inner product after rescaling the coordinates
of one evaluation vector.

\begin{samepage}
\begin{lemma}\label{lem:dimension}
Let \(\mathcal U_+\) and \(\mathcal U_-\) be spaces of polynomials
in \(x,u,y,v\) that are symmetric within both pairs. Under exchange
of the pairs the members of \(\mathcal U_+\) are symmetric and the
members of \(\mathcal U_-\) are antisymmetric. Suppose \(K\) is an
antisymmetric bivariate polynomial that is nonzero at the label
pair of each edge. Suppose for every \(P\in\mathcal U_+\) and
\(Q\in\mathcal U_-\) the polynomial
\[
 PQK(x,u)K(y,v)\Delta
\]
satisfies the hypotheses of Lemma~\ref{lem:polynomial-test} with
\(U=W\) the full vertex set. Then
\[
 \dim E(\mathcal U_+)+\dim E(\mathcal U_-)\le I(D).
\]
\end{lemma}
\end{samepage}

\begin{proof}
Apply \eqref{eq:cycles} to \(PQK(x,u)K(y,v)\Delta\).
Terms with a zero edge chain vanish by bilinearity. The
factor \(\Delta\) removes terms with a common endpoint, and
terms with \(J=0\) are zero as well. The possible nonzero terms
thus come from \(\mathcal T\).

Reversing an edge negates \(J\) and the \(K\) factor on
that edge. Exchanging the two edges negates \(J\) and \(Q\),
and interchanges the two \(K\) factors in their product.
All other factors are invariant under these operations.
The sign changes cancel, giving the same term for all
\(2\cdot2\cdot2=8\) choices of order and directions. Dividing
by eight gives
\[
 \sum_{\tau\in\mathcal T}d_\tau E(P)_\tau E(Q)_\tau=0,
\]
where, for the chosen order \([ij],[h\ell]\) of the directed
edges,
\[
 d_\tau=w_iw_jw_hw_\ell\,J([ij],[h\ell])
     K(\xi_i,\xi_j)K(\xi_h,\xi_\ell)
     \Delta(\xi_i,\xi_j,\xi_h,\xi_\ell).
\]
The four weights are nonzero. The definition of \(\mathcal T\)
gives \(J\ne0\) and four distinct endpoints, so \(\Delta\ne0\)
too. Both values of \(K\) are nonzero by hypothesis. Thus
\(d_\tau\ne0\) for every \(\tau\), and the diagonal map
\((\Lambda z)_\tau=d_\tau z_\tau\) is invertible.

In the standard Euclidean inner product on
\(\mathbb R^{\mathcal T}\), this sum is
\(\langle\Lambda E(P),E(Q)\rangle\). Hence
\(\Lambda E(\mathcal U_+)\) and \(E(\mathcal U_-)\)
are orthogonal under that inner product. A vector \(z\)
in their intersection satisfies
\[
 \langle z,z\rangle=\sum_{\tau\in\mathcal T}z_\tau^2=0,
\]
so \(z=0\). Their sum is a subspace of \(\mathbb R^{\mathcal T}\)
with dimension equal to the sum of their dimensions.
The map \(\Lambda\) preserves dimension, so
\[
 \dim E(\mathcal U_+)+\dim E(\mathcal U_-)\le|\mathcal T|\le I(D).
\]
\end{proof}

Vanishing when two endpoints coincide at every vertex label
will allow us to divide by their difference.

\begin{lemma}\label{lem:division}
Let \(P\ne0\) be symmetric within each pair. Suppose its degrees
in \(x\) and \(y\) sum to less than the number \(n\) of vertex
labels, and \(P(\xi_i,u,\xi_i,v)=0\) as a polynomial in \(u,v\)
for every \(i\). Then \(\Delta\) divides \(P\). The quotient
has degree two less in each variable and is symmetric within each
pair. If \(P\) is symmetric or antisymmetric under pair exchange,
so is the quotient. The quotient also preserves zeros at
independent edge pairs and vanishing on fixed vertex pairs in
the sense of Section~\ref{subsec:polynomials}.
\end{lemma}

\begin{proof}
Collect \(P(x,u,x,v)\) by powers of \(u,v\). Each coefficient
has degree in \(x\) at most the sum of the original degrees in
\(x\) and \(y\). It vanishes at the \(n\) labels and has degree
less than \(n\), so it is zero. Thus \(P(x,u,x,v)\) is zero.
This is the remainder when we divide by \(y-x\) as a polynomial
in \(y\), so \(x-y\) divides \(P\). Symmetry within each pair gives
zero also when \(x=v\), \(u=y\), or \(u=v\). Under each of
these substitutions the previously removed factors are nonzero
polynomials, since the substitution equates just the two variables
in the new factor. The polynomial ring in the remaining variables
has no zero divisors, so the quotient still vanishes under that
substitution and can be divided by the new factor. This gives
\(\Delta\mid P\).

Write \(P=\Delta R\). Degrees in each variable add under
multiplication, and \(\Delta\) has degree two in each, so every
degree drops by two. The swaps within pairs and the exchange
of pairs fix \(\Delta\). Applying any such swap to \(\Delta R\)
therefore gives the same symmetry or antisymmetry for \(R\)
as for \(P\), by cancellation of \(\Delta\).

At an independent edge pair \(\Delta\) is nonzero, so
\(P=0\) there implies \(R=0\) there. To check vanishing on a
fixed vertex pair, substitute \(x=\xi_i,u=\xi_j\). The value
of \(\Delta\) is a product of four nonzero linear polynomials
in \(y,v\), hence nonzero. If the substitution gives zero
for \(P\) as a polynomial in \(y,v\), it gives zero for \(R\)
as well. The reversed order and substitutions in \(y,v\)
give the other cases.
\end{proof}

\section{Deleting a matching}\label{sec:matching}

\subsection{Odd order}\label{subsec:matching-odd}

Let \(n=2k+1\) and \(0\le t\le k\). For \(k\le1\), the graph
is a subgraph of \(K_3\) and the formula gives zero.
For \(k\ge2\), we use Construction~1 (Can drawings)
in the proof of Felsner's Proposition~18. It gives
a spherical arc drawing of \(K_{2k+1}-M\) with
\[
H(2k+1)-t\binom{k}{2}+\binom{t}{2}
\]
crossings \cite[Proposition~18]{felsner}.
We use Construction~1 rather than Construction~2
(Intersecting great arcs), in which all \(k\) great
arcs pass through a common point. If the chosen
drawing has any multiple intersection, we resolve
it locally using the perturbation argument in
Section~\ref{subsubsec:matching-even-upper};
this preserves the crossing pairs and their number.
Stereographic projection from a point outside the
drawing then gives a plane drawing with the same
number of crossings.

\begin{figure}[!htbp]
 \centering
 \begin{tikzpicture}[x=1.2cm,y=0.93cm,>=stealth,
     every node/.style={font=\small}]
   \draw[->,black!69] (0.6,0.6)--(4.77,0.6) node[right] {\(X\)};
   \draw[->,black!69] (0.6,0.6)--(0.6,4.47) node[above] {\(u\)};
   \foreach \j/\tick in {1/1,1.5/\frac32,2/2,2.5/\frac52,3/3,3.5/\frac72} {
     \draw[black!65,line width=0.45pt] (\j,0.6)--(\j,0.54)
       node[below,inner sep=2pt] {\(\tick\)};
     \draw[black!65,line width=0.45pt] (0.6,\j)--(0.54,\j)
       node[left,inner sep=2pt] {\(\tick\)};
   }
   \draw[proof highlight] (0.79,1.29)--(3.71,4.21)
     node[above left,inner sep=2pt] {\(X=u-\tfrac12\)};
   \draw[proof missing] (1.26,0.76)--(4.39,3.89)
     node[right,inner sep=4pt] {\(X=u+\tfrac12\)};
   \foreach \j in {1,2,3} {
     \fill[proofblue] (\j,{\j+0.5}) circle[radius=2.2pt];
     \draw[prooforange,fill=white,line width=0.8pt]
       ({\j+0.5},\j) circle[radius=2.25pt];
   }
 \end{tikzpicture}
 \caption{The matching points for \(t=3\).
 The filled dots are \((\alpha_j,\beta_j)\), and the open dots
 are \((\beta_j,\alpha_j)\). On either line, substituting
 \(X=u\pm\tfrac12\) turns \(f(u)+Xg(u)\) into a polynomial in \(u\).\figureaidisclosure}
 \label{fig:matching-points}
\end{figure}
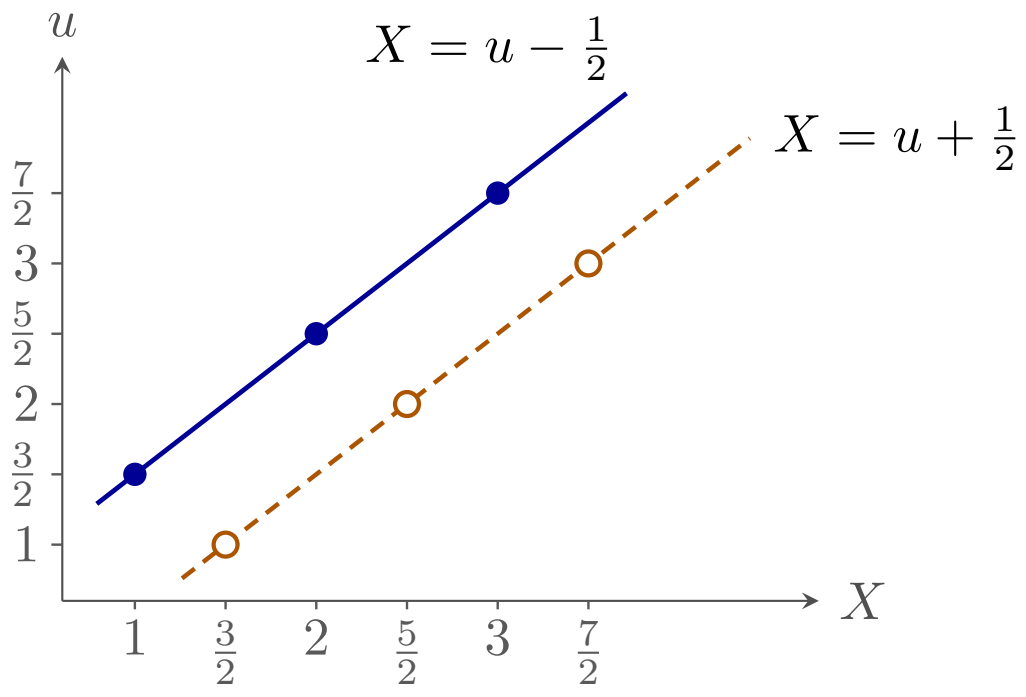

Index the vertices by \(1,\ldots,n\) and write \(\xi_i\) for
the label of vertex \(i\). Label the ends of the \(j\)th matching
edge by \(\alpha_j=j\) and \(\beta_j=j+\tfrac12\), for
\(1\le j\le t\). Give the uncovered vertices distinct negative
labels. For each covered vertex \(i\), write \(\eta_i\)
for its mate's label. The ordered matching points
\((\xi_i,\eta_i)\) are \((\alpha_j,\beta_j)\) on the line
\(X=u-\tfrac12\) and \((\beta_j,\alpha_j)\) on the line
\(X=u+\tfrac12\) (Figure~\ref{fig:matching-points}).
Substituting these expressions for \(X\) lets us interpolate
in \(u\) along each line.

\begin{samepage}
\subsubsection{Prescribing the tests at vertices}

To use \eqref{eq:cycles}, the polynomial in its summand must
vanish when either pair of variables is evaluated at a missing
edge. A sum of products \(r(x,u)s(y,v)\) has the required
zeros if each factor vanishes at the ordered matching points.
Let \(V\) be the space of polynomials in \(u\) of degree at
most \(k-1\). Let \(\mathcal A\) be the subspace of
\(\mathcal P_{k,k-1}\) consisting of the polynomials \(r(X,u)\)
with \(r(\xi_i,\eta_i)=0\) at every covered vertex \(i\).
When the two edges in \eqref{eq:cycles} start at the same
vertex \(i\), we evaluate the sum of products at \(x=y=\xi_i\).
\par
\end{samepage}

\begin{lemma}[Degree-bounded interpolation]
\label{lem:interpolation}
Suppose \(k\ge3\) and \(1\le t\le k\). At each vertex \(i\),
let \(Q_i(u,v)\in\mathcal P_{k-1,k-1}\) be antisymmetric in
\(u,v\). At a covered vertex \(i\), assume \(Q_i(\eta_i,v)\)
and \(Q_i(u,\eta_i)\) are the zero polynomials in \(v\) and
\(u\), respectively. There are finitely many pairs
\(r_j,s_j\in\mathcal A\) such that, for every \(i\),
\[
 Q_i(u,v)=\sum_j r_j(\xi_i,u)s_j(\xi_i,v).
\]
\end{lemma}

\begin{proof}
\noindent\emph{Step 1. Interpolation of the target matrix
and matching-point values.}
\par\smallskip
Put \(\mathbf m(z)=(1,z,\ldots,z^{k-1})^{\mathsf T}\),
where \({}^{\mathsf T}\) denotes transpose. If two factors
\(r(X,u),s(X,v)\) have coefficient columns \(b(X),c(X)\),
their product is
\(\mathbf m(u)^{\mathsf T}b(X)c(X)^{\mathsf T}\mathbf m(v)\).
Thus a sum of these products corresponds to a sum of
outer products of polynomial columns.

Write the coefficients of \(Q_i(u,v)\) in a \(k\)-by-\(k\)
matrix, with rows for powers of \(u\) and columns for
powers of \(v\), in increasing order. Interpolate each
matrix entry at the \(2k+1\) distinct labels \(\xi_i\).
This gives a polynomial matrix \(R(X)\) with entries of
degree at most \(2k\) and with
\(\mathbf m(u)^{\mathsf T}R(\xi_i)\mathbf m(v)=Q_i(u,v)\).
Each \(R(\xi_i)\) is skew-symmetric since swapping \(u,v\)
transposes the coefficient matrix. Every entry of
\(R^{\mathsf T}+R\) has degree at most \(2k\) and vanishes
at \(2k+1\) labels. It follows that \(R^{\mathsf T}=-R\).
Differentiating entrywise gives \((R')^{\mathsf T}=-R'\).
To decompose \(R\) into outer products, we need columns
satisfying the matching conditions with small degree in \(X\).

Polynomials \(f(u)+Xg(u)\) with \(f,g\in V\) can take
arbitrary values at the \(2t\) ordered matching points.
For \(t\ne2\), take \(f,g\) of degree at most \(t-1\le k-1\)
and suppose \(f(u)+Xg(u)\) vanishes at all these points. Put
\[
 p_\alpha(u)=\prod_{j=1}^t(u-\alpha_j),\qquad
 p_\beta(u)=\prod_{j=1}^t(u-\beta_j),
\]
and let \(a\) be the coefficient of \(u^{t-1}\) in \(g\).
On \(X=u-\tfrac12\), we have \(f(u)+(u-\tfrac12)g(u)\).
Its coefficient at \(u^t\) is \(a\) and it vanishes at
the \(\beta_j\). Subtracting \(a p_\beta(u)\) leaves a
polynomial of degree at most \(t-1\) with \(t\) distinct
roots, so
\[
 f(u)+(u-\tfrac12)g(u)=a p_\beta(u).
\]
On \(X=u+\tfrac12\), the original polynomial is therefore
\(a p_\beta(u)+g(u)\). Its zeros at the \(\alpha_j\) give
\(g(\alpha_j)=-a p_\beta(\alpha_j)\). These are also the
values of \(a(p_\alpha-p_\beta)\) at the \(\alpha_j\).
Both \(g\) and \(a(p_\alpha-p_\beta)\) have degree at
most \(t-1\), so agreement at the \(t\) points makes them
equal. The coefficient of \(u^{t-1}\) gives
\[
 a=a\sum_{j=1}^t(\beta_j-\alpha_j)=at/2.
\]
Since \(t\ne2\), we have \(a=0\), hence \(g=0\) and then
\(f=0\). The evaluation map is injective on this space
of dimension \(2t\), and the \(2t\) point values form a
space of the same dimension. Thus all point values can
be prescribed.

For \(t=2\), fix one point and index the other three by
\(j,h,\ell\). The polynomial
\((X-\xi_j)(u-\eta_h)(u-\eta_\ell)\) vanishes at those
three points. The four first coordinates are distinct,
and the four second coordinates are distinct because
the mate map permutes the covered vertices. Thus the
polynomial is nonzero at the fixed point. Its degree in
\(X\) is one and its degree in \(u\) is two, which is at
most \(k-1\) since \(k\ge3\). Divide by its value at
the fixed point to make that value one. The four choices
of fixed point give four polynomials whose linear combinations
give any prescribed values.

\medskip
\noindent\emph{Step 2. Construction of the polynomial matrix.}
\par\smallskip
We choose columns from nested coefficient spaces. The degree
count for their determinant is analogous to the polynomial-minor
argument in \cite[Lemma~2.1]{openai-bipartite}.
For \(d=0,1,2\), let \(V_d\) be the space of coefficients
of \(X^d\) in members of \(\mathcal A\) of \(X\)-degree at most
\(d\). Multiplication by \(X\) keeps the matching zeros and
carries the coefficient at \(X^d\) to the one at \(X^{d+1}\).
Thus \(V_0\subseteq V_1\subseteq V_2\). To see that \(V_2=V\),
take any \(b(u)\in V\). Choose \(f(u)+Xg(u)\) with the same
values as \(X^2b(u)\) at the matching points. The difference
belongs to \(\mathcal A\) and has coefficient \(b(u)\) at
\(X^2\).

Extend a basis of \(V_0\) to a basis of \(V_1\), then
to a basis of \(V_2=V\). For a basis element chosen at
stage \(d\), take a polynomial in \(\mathcal A\) with
that element as its coefficient at its highest power
\(X^d\). Write the \(k\) chosen polynomials as
\(\mathbf m(u)^{\mathsf T}b_j(X)\), where \(b_j(X)\)
is the column of coefficients in \(u\). Let \(B(X)\)
have columns \(b_1,\ldots,b_k\). Let \(d_j\) be the
degree of \(b_j\) in \(X\), meaning the highest power
appearing in any of its entries. The leading vector of
\(b_j\) is its coefficient at \(X^{d_j}\). These vectors
form a basis in coefficient coordinates, so their matrix
\(B_*\) is invertible.

Evaluation of \(f(u)+Xg(u)\) at the matching points
is surjective, so its kernel has dimension \(2k-2t\).
Taking the coefficient of \(X\) on this kernel has image
\(V_1\). The polynomials that it sends to zero are constant
in \(X\) and form \(V_0\). By rank-nullity,
\(\dim V_0+\dim V_1=2k-2t\). The basis construction gives
\(\dim V_1-\dim V_0\) columns of degree one and
\(k-\dim V_1\) of degree two. The rest have degree zero.
Consequently
\[
 \sum_{j=1}^k d_j
 =(\dim V_1-\dim V_0)+2(k-\dim V_1)
 =2k-\dim V_0-\dim V_1=2t.
\]
By multilinearity in the columns, \(\det B(X)\) has degree
at most \(\sum_j d_j\), with coefficient \(\det B_*\ne0\)
at that degree. Thus its degree is \(2t\).

At a covered vertex \(i\), the row
\(\ell_i=\mathbf m(\eta_i)^{\mathsf T}\) evaluates a column
of coefficients at the mate's label. Thus
\(\ell_iB(\xi_i)=0\), since all the columns represent members
of \(\mathcal A\). The row \(\ell_i\) starts with a \(1\),
so it is nonzero and \(\det B(\xi_i)=0\). Since \(\det B\)
has degree \(2t\), the \(2t\) distinct covered labels are
all its roots and each is simple.

\medskip
\noindent\emph{Step 3. Polynomiality of the transformed matrix.}
\par\smallskip

Let \(C(X)\) be the adjugate of \(B(X)\), the transpose
of its cofactor matrix. The cofactor expansion gives
\(BC=CB=(\det B)I_k\), where \(I_k\) is the identity
matrix of size \(k\). Hence over the rational functions
in \(X\) we can write \(R=BSB^{\mathsf T}\), where
\[
 S(X)=\frac{C(X)R(X)C(X)^{\mathsf T}}{(\det B(X))^2}.
\]
To show that \(S\) is polynomial, we check that each entry
of the numerator has a double zero at each covered label.

Fix a covered vertex \(i\). If \(B(\xi_i)\) has rank \(k-1\),
its left kernel is one-dimensional and contains \(\ell_i\),
so it is spanned by \(\ell_i\). Since \(C(\xi_i)B(\xi_i)=0\),
each row of \(C(\xi_i)\) belongs to that kernel. If the rank
is smaller, every \((k-1)\)-minor vanishes and \(C(\xi_i)=0\).
Thus in both cases the rows of \(C(\xi_i)\) are multiples
of \(\ell_i\).

The coefficients of \(Q_i(\eta_i,v)\) form the row
\(\ell_iR(\xi_i)\), and those of \(Q_i(u,\eta_i)\)
form the column \(R(\xi_i)\ell_i^{\mathsf T}\). Both
are zero by hypothesis. The row description of \(C(\xi_i)\)
now gives \(CR=RC^{\mathsf T}=0\) at \(\xi_i\), so
\(CRC^{\mathsf T}\) vanishes there. Its derivative is
\[
 C'RC^{\mathsf T}+CR'C^{\mathsf T}+CR(C')^{\mathsf T}.
\]
The first and third terms vanish at \(\xi_i\) because
they contain \(RC^{\mathsf T}\) and \(CR\), respectively.
Each entry of the middle term at \(\xi_i\) is a multiple
of \(\ell_iR'(\xi_i)\ell_i^{\mathsf T}\). This scalar
equals its transpose, and transposition negates it because
\(R'(\xi_i)\) is skew-symmetric. Thus it is zero, and
the entire derivative vanishes at \(\xi_i\).

If \(f(X)\) is an entry of the numerator, write
\(f(X)=(X-\xi_i)g(X)\) using \(f(\xi_i)=0\).
Since \(f'(\xi_i)=g(\xi_i)=0\), the factor \(X-\xi_i\)
divides \(g\) as well. The factors \((X-\xi_i)^2\)
for the distinct covered labels are relatively prime.
Their product is a nonzero scalar multiple of \((\det B)^2\),
so division by \((\det B)^2\) gives a polynomial in every
entry of \(S\).

\medskip
\noindent\emph{Step 4. Degree bounds and decomposition.}
\par\smallskip

We must allocate the powers of \(X\) in \(S\) between
the two factors so each has degree at most \(k\).
If \(S=0\), then \(R=0\) and the empty sum suffices.
Otherwise let \(m\) be the largest \(d_j+\deg S_{jh}+d_h\)
over the nonzero entries \(S_{jh}\). Expanding
\(R=BSB^{\mathsf T}=\sum_{j,h} b_jS_{jh}b_h^{\mathsf T}\),
the coefficient at \(X^m\) is \(B_* A B_*^{\mathsf T}\),
where \(A_{jh}\) is the leading coefficient of \(S_{jh}\)
if \(d_j+\deg S_{jh}+d_h=m\), and zero otherwise.
At least one term attains \(m\), so \(A\ne0\).
Because \(B_*\) is invertible, \(B_* A B_*^{\mathsf T}\ne0\).
All entries of \(R\) have degree at most \(2k\), hence
\(m\le2k\). In particular,
\(\deg S_{jh}\le2k-d_j-d_h\) for each nonzero entry.

For each nonzero monomial \(aX^e\) of \(S_{jh}\), split
the power by taking \(e_1=\min(e,k-d_j)\) and
\(e_2=e-e_1\). Both are nonnegative since \(d_j\le2\le k\).
We have \(e_1\le k-d_j\). If \(e>k-d_j\),
then \(e_2=e-(k-d_j)\le k-d_h\), and otherwise \(e_2=0\).
The columns \(aX^{e_1}b_j\) and \(X^{e_2}b_h\) thus have
degree at most \(k\). Multiplication by a power of \(X\)
preserves the zeros at the matching points, so both columns
represent polynomials in \(\mathcal A\). Their outer
product is \(aX^e b_jb_h^{\mathsf T}\). The sum of these
products over the monomials of \(S\) is \(R(X)\). Evaluate at
\(X=\xi_i\) and multiply on the left by
\(\mathbf m(u)^{\mathsf T}\) and on the right by
\(\mathbf m(v)\) to get the asserted identity for \(Q_i\).
\end{proof}

\begin{samepage}
\subsubsection{Evaluating at crossings}\label{subsubsec:matching-evaluations}

For \(t\ge1\), take \(k\ge3\) and let \(D\) be an optimal
polygonal drawing of \(K_n-M\). For \(t=0\), take \(k\ge2\)
and let \(D\) be any polygonal drawing of \(K_n\) in which,
at each vertex \(i\), we can choose an incident edge \(ij_0\)
that participates in every crossing between edges incident
with \(i\). At a vertex with no such crossings, any incident
edge qualifies. In particular, an optimal polygonal drawing
of \(K_n\) meets the hypothesis.
\par
\end{samepage}

Set \(d=k-2\), \(W=\mathcal S_d\), and \(c=\dim W=\binom{k}{2}\).
Let \(W_0\) be the subspace of \(W\) vanishing at the label
pairs of the edges in \(M\). Since members of \(W\) are
symmetric, either order gives the same value, so each
matching edge imposes at most one linear condition.
Thus \(\dim W_0\ge c-t\), with \(W_0=W\) for \(t=0\).

Let \(\mathcal U_+\) consist of the polynomials in
\(W_0\otimes W_0\) that are symmetric under exchange of
the two variable pairs. Let \(\mathcal U_-\) consist of the
polynomials in \(W\otimes W\) that are antisymmetric under
that exchange. Every polynomial in either space is symmetric
within each pair. A polynomial in \(\mathcal U_+\) also
vanishes if either pair is evaluated at a matching edge.

Let \(E\) be the evaluation map for \(D\) from
Section~\ref{sec:tools}. Suppose \(E\) vanishes on a nonzero
polynomial in one of the two spaces. Choose such a polynomial
\(P\) of least degree in \(x\).
It vanishes on every pair in \(\mathcal T\), in either
edge order and either direction on each edge. Apply
\eqref{eq:cycles} with both vertex sets equal to the full
vertex set, using
\[
 \Psi=P(x,u,y,v)(u-v)(u-y)(v-x)A(x,u,y,v).
\]
The factors \(u-v,u-y,v-x\) give zero when both edges end
at the same vertex, when the first ends where the second starts,
or when the second ends where the first starts, respectively.
Among pairs of distinct incident edges, only those starting
at the same vertex can contribute. The factor \(A\) will
let us choose which common start to test.

Take \(A\) of degree at most \(k\) in each of \(x,y\) and at
most \(k-1\) in each of \(u,v\). Each of \(x,y\) occurs in
one difference and each of \(u,v\) in two. Thus the degrees
of \(\Psi\) are at most \((k-2)+1+k\) in \(x,y\) and
\((k-2)+2+(k-1)\) in \(u,v\), both equal to \(n-2\).
If \(P\in\mathcal U_+\), it supplies the zeros on \(M\).
If \(P\in\mathcal U_-\) and \(t\ge1\), require \(A\) to vanish
whenever either pair is evaluated at a matching edge.
All hypotheses of Lemma~\ref{lem:polynomial-test} now hold.

For independent edges, \(P\) vanishes if the pair is in
\(\mathcal T\), and \(J\) vanishes otherwise. An edge paired
with itself in either direction gives zero by skew-symmetry
and bilinearity of \(J\). Terms with a missing edge have
zero edge chain. Hence only pairs \([ij],[i\ell]\) with common
start \(i\) remain. Write \(N(i)\) for the set of neighbors
of \(i\), and put \(P_i(u,v)=P(\xi_i,u,\xi_i,v)\), of degree
at most \(k-2\) in each variable.

Write \(w_j^{(i)}=(\xi_j-\xi_i)w_j\) for \(j\ne i\).
This is the weight after removing \(\xi_i\) from the full
list of labels, since \(\xi_j-\xi_i\) drops out of the
denominator. At a common start \(i\), the factors \(u-y\)
and \(v-x\) give exactly \(\xi_j-\xi_i\) and \(\xi_\ell-\xi_i\).
The two occurrences of \(\xi_i\) give \(w_i^2\), and \(u-v\)
gives \(\xi_j-\xi_\ell\). Thus \eqref{eq:cycles} becomes
\begin{equation}\label{eq:local}
 \sum_i w_i^2\!\sum_{j,\ell\in N(i)}
 w_j^{(i)}w_\ell^{(i)}J([ij],[i\ell])(\xi_j-\xi_\ell)
 P_i(\xi_j,\xi_\ell)A(\xi_i,\xi_j,\xi_i,\xi_\ell)=0.
\end{equation}

Write \(L_i\) for \(L_{\mathbf s}\) when \(\mathbf s\) lists
the labels of the neighbors in the cut order at \(i\).
If two distinct outward edges \([ij],[i\ell]\) have disjoint
interiors, the only contribution to \(J([ij],[i\ell])\) is
the vertex term \(S(p,q)\), where \(p,q\) are their positions
in the list. Both entries are zero for \(j=\ell\).
At an uncovered vertex the weights \(w_j^{(i)}\) are the
weights of the neighbor list. At a covered vertex the
neighbor list also omits \(\eta_i\). Its weights are then
\(g_i(\xi_j)w_j^{(i)}\), where \(g_i(z)=z-\eta_i\), since
the factor \(\xi_j-\eta_i\) also drops out of the denominator.

\begin{figure}[!htbp]
 \centering
 \begin{tikzpicture}[every node/.style={font=\small}]
   \fill[proofblue!10] (2.15,-0.45) rectangle (3.01,0.43);
   \foreach \j in {1,...,7} {
     \coordinate (x\j) at ({0.86*(\j-1)},0);
     \node[proof vertex] at (x\j) {};
     \node[below,inner sep=2.8pt] at (x\j) {\(\xi_\j\)};
   }
   \draw[proof highlight,line width=0.62pt] (0,0.21)--(0,0.36)
     --(1.72,0.36)--(1.72,0.21);
   \draw[proof edge,draw=prooforange,line width=0.62pt] (3.44,0.21)--(3.44,0.36)
     --(5.16,0.36)--(5.16,0.21);
   \node[above] at (0.86,0.36) {Roots of \(f\)};
   \node[above] at (4.30,0.36) {Roots of \(h\)};
   \node[below] at (2.58,-0.51) {\(f(\xi_4)h(\xi_4)=1\)};
   \begin{scope}[xshift=9.0cm]
     \foreach \j/\angle in {1/-146,2/-90,3/-34,5/28,6/90,7/152} {
       \coordinate (w\j) at (\angle:0.96);
       \ifnum\j=7\relax
          \draw[proof edge,draw=black!60,densely dashed] (0,0)--(w\j);
       \else
         \draw[proof edge] (0,0)--(w\j);
       \fi
       \node[proof vertex] at (w\j) {};
       \node[inner sep=0pt] at (\angle:1.23) {\(\xi_\j\)};
     }
     \node[proof vertex] at (0,0) {};
     \node[inner sep=1pt] at (53:0.43) {\(\xi_4\)};
   \end{scope}
 \end{tikzpicture}
 \caption{Isolating vertex \(4\) when \(k=3\).
 The product \(fh\) is zero at all six other labels.
 On the right, the dashed spoke \(47\) is the edge \(ij_0\)
 chosen in the drawing of \(K_7\) when \(t=0\).
 The factors \(b(u)b(v)\) remove every term using this
 spoke from the local sum.\figureaidisclosure}
 \label{fig:local-test}
\end{figure}
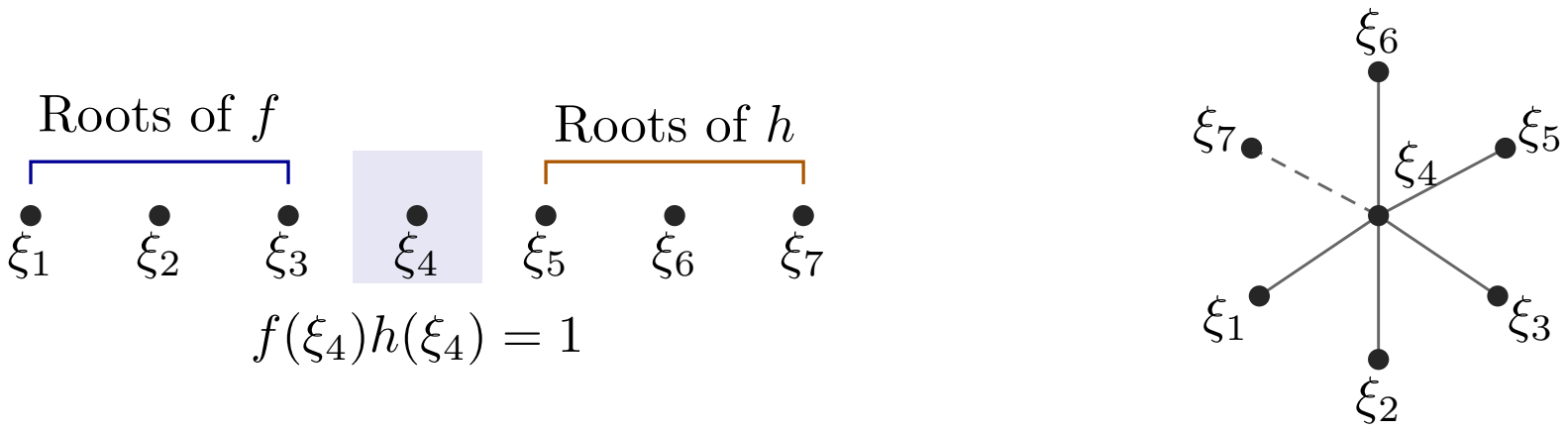

Suppose \(P\in\mathcal U_+\) or \(t=0\), and fix a vertex
\(i\). The polynomial
\[
 \prod_{a\ne i}\frac{X-\xi_a}{\xi_i-\xi_a}
\]
is \(1\) at \(\xi_i\) and \(0\) at every other label.
Split its \(2k\) factors into two groups of \(k\) to write
it as \(f(X)h(X)\) with both factors of degree \(k\)
(Figure~\ref{fig:local-test}). For any \(Q\in\mathcal P_{k-1,k-1}\),
take \(A=f(x)h(y)Q(u,v)\). In \eqref{eq:local} the two
factors \(f,h\) are evaluated at the same label. Only the
inner sum at \(i\) survives, with test \(Q\), and we can
cancel its nonzero multiplier \(w_i^2\).

For \(t=0\), let \(ij_0\) be the edge chosen at \(i\).
Put \(b(z)=z-\xi_{j_0}\) and take \(Q=b(u)b(v)R(u,v)\)
for an arbitrary \(R\in\mathcal P_{k-2,k-2}\), so \(Q\) has
degree at most \(k-1\) in each variable. The factors \(b(u)\)
and \(b(v)\) give zero when \(j=j_0\) and when \(\ell=j_0\),
respectively. By the drawing hypothesis, any two remaining
edges at \(i\) have disjoint interiors. They keep their
relative order when \(ij_0\) is omitted. Thus \(J\) gives
the sign \(S(p,q)\) in the shortened list \(\mathbf s'\).
For each remaining \(j\), multiplying \(w_j^{(i)}\)
by \(b(\xi_j)\) gives the weight on \(\mathbf s'\), since
its denominator omits \(\xi_j-\xi_{j_0}\). The same holds
for \(\ell\). We obtain \(L_{\mathbf s'}(P_i,R)=0\)
for every \(R\in\mathcal P_{k-2,k-2}\). The list has
\(2k-1=2(k-1)+1\) labels, and \(P_i\) has degree
at most \(k-2\) in each variable. Part~2 of
Lemma~\ref{lem:order} with \(r=k-1\) gives \(P_i=0\).

Now let \(t\ge1\). Since \(D\) is optimal, edges with a
common endpoint have disjoint interiors. For
\(P\in\mathcal U_+\) and an uncovered vertex \(i\), the
remaining local sum says \(L_i(P_i,Q)=0\) for every
\(Q\in\mathcal P_{k-1,k-1}\). All \(2k\) other vertices are
neighbors of \(i\), so Part~1 of Lemma~\ref{lem:order} with
\(r=k\) gives \(P_i=0\).

If \(P\in\mathcal U_+\) and \(i\) is covered, the matching
zeros of \(P\) give \(P_i(\eta_i,v)=P_i(u,\eta_i)=0\).
Divide first by \(g_i(u)\) using the first zero. At
\(v=\eta_i\), the quotient times the nonzero polynomial
\(g_i(u)\) vanishes identically in \(u\), so the quotient
also vanishes there and is divisible by \(g_i(v)\).
Thus \(P_i=g_i(u)g_i(v)R_i\), where
\(R_i\in\mathcal P_{k-3,k-3}\). In the local sum the
two factors turn \(w_j^{(i)},w_\ell^{(i)}\) into the
weights on the neighbor list. This gives
\(L_i(R_i,Q)=0\), in particular for every
\(Q\in\mathcal P_{k-2,k-2}\). There are \(2k-1\) neighbors,
since the mate is missing. Part~2 of Lemma~\ref{lem:order}
with \(r=k-1\) gives \(R_i=0\) and hence \(P_i=0\).

For \(P\in\mathcal U_-\) and \(t\ge1\), the test \(A\)
must supply the matching zeros. Fix \(i\). In
Lemma~\ref{lem:interpolation}, prescribe the zero polynomial
at all other vertices. If \(i\) is uncovered, prescribe
any antisymmetric \(Q\in\mathcal P_{k-1,k-1}\) there.
If \(i\) is covered, prescribe \(g_i(u)g_i(v)Q(u,v)\) for
any antisymmetric \(Q\in\mathcal P_{k-2,k-2}\). This
product is antisymmetric because \(g_i(u)g_i(v)\) is
symmetric. It has degree at most \(k-1\) in each
variable and vanishes when either is set to \(\eta_i\).
The lemma gives \(A(x,u,y,v)=\sum_j r_j(x,u)s_j(y,v)\)
that restricts to the prescribed polynomial at each
common start. Each factor is in \(\mathcal A\), so
\(A\) has the required degrees and zeros.

Only the sum at \(i\) survives in \eqref{eq:local}. At a
covered vertex the two \(g_i\) factors again convert the
weights to those on the neighbor list. Cancelling \(w_i^2\)
gives \(L_i(P_i,Q)=0\) for all the antisymmetric \(Q\) just
chosen. Since \(x=y=\xi_i\) in \(P_i\), swapping \(u,v\)
exchanges the two pairs in \(P\) and negates its value.
Thus \(P_i\) is antisymmetric. For a symmetric \(Q\),
the product \(P_iQ\) is antisymmetric, while the weight
\(\lambda_p\lambda_q S(p,q)(s_p-s_q)\) in \(L_i\) is
symmetric in \(p,q\). The terms cancel in pairs, giving
\(L_i(P_i,Q)=0\) for symmetric tests as well. Every test
of the allowed degrees is the sum of its symmetric and
antisymmetric parts, obtained by taking half the sum and
half the difference with its swap. Hence \(L_i(P_i,Q)=0\)
for every test of those degrees.
At an uncovered vertex there are \(2k\) neighbors and the
test degree is at most \(k-1\) in each variable. At a covered
vertex there are \(2k-1\) neighbors and the test degree is
at most \(k-2\). We get \(P_i=0\) by Part~1 and Part~2 of
Lemma~\ref{lem:order}, respectively.

We have \(P(\xi_i,u,\xi_i,v)=0\) as a polynomial for every
\(i\) in all cases. The degrees of \(P\) in \(x,y\) sum to
at most \(2d<n\), so Lemma~\ref{lem:division} gives
\(\Delta\mid P\). If \(d<2\), which occurs at \(k=2,3\),
this is impossible. A nonzero multiple of \(\Delta\) has
degree at least two in \(x\), whereas \(P\) has degree at
most \(d\).

If \(d\ge2\), the quotient \(P/\Delta\) is nonzero and
has degree at most \(d-2\) in each variable. It is symmetric
within each pair, so it belongs to \(W\otimes W\) by
Section~\ref{subsec:polynomials}. If \(P\in\mathcal U_+\),
the quotient inherits its matching zeros in each pair and
hence belongs to \(W_0\otimes W_0\). Its symmetry or
antisymmetry under pair exchange is the same as that of \(P\),
so it belongs to the same one of \(\mathcal U_+\) and
\(\mathcal U_-\). It still vanishes on \(\mathcal T\) because
\(\Delta\ne0\) on independent pairs. Its degree in \(x\)
is two less than that of \(P\), contradicting the choice
of \(P\) in the kernel. Thus \(E\) is injective on both spaces.

In Lemma~\ref{lem:dimension} take \(K(x,u)=x-u\).
It is antisymmetric and is nonzero at every edge because
the labels are distinct. In the product test, the two
polynomials contribute degree at most \(2(k-2)\) in
each variable. The \(K\) factor on that pair contributes
one more and \(\Delta\) contributes two, for a total
of at most \(2(k-2)+3=n-2\). The factor in
\(\mathcal U_+\) supplies the matching zeros in both
pairs. The lemma therefore applies, and injectivity
gives \(I(D)\ge\dim\mathcal U_++\dim\mathcal U_-\).

Write \(a=\dim W_0\). In a product basis, exchanging the
pairs transposes the coefficient matrix. A symmetric
\(a\)-by-\(a\) matrix is determined by its \(a\) diagonal
entries and its \(\binom a2\) entries above the diagonal,
so \(\dim\mathcal U_+=\binom{a+1}{2}\). A skew-symmetric
\(c\)-by-\(c\) matrix has zero diagonal and is determined
by its entries above it, so \(\dim\mathcal U_-=\binom c2\).
If \(k\ge3\), then \(c=\binom{k}{2}\ge k\ge t\). The
remaining case \(k=2,t=0\) also has \(c\ge t\). Thus
\(a\ge c-t\ge0\), which gives
\begin{equation}\label{eq:matching-odd-bound}
 I(D)\ge \binom{c-t+1}{2}+\binom c2
 =\frac{(c-t)(c-t+1)+c(c-1)}{2}
 =c^2-tc+\binom t2 .
\end{equation}
In particular, for \(t=0\) this proves \(I(D)\ge c^2=H(2k+1)\)
for every complete-graph drawing satisfying the stated
condition on crossings between incident edges.

For example, deleting one edge from \(K_7\) gives \(d=1\)
and \(W\) with basis \(1,x+u,xu\), so \(c=3\). Evaluation
at the missing edge is a nonzero linear functional on \(W\),
since it sends \(1\) to \(1\). Its kernel \(W_0\) has
dimension \(a=2\). The two polynomial spaces contribute
\(\binom{2+1}{2}=3\) and \(\binom 32=3\), giving the
lower bound of six crossings.

For an optimal drawing, \(I(D)=\crn(K_n-M)\).
The lower bound in \eqref{eq:matching-odd-bound} equals
Felsner's upper bound, proving the odd-order formula
in Theorem~\ref{thm:matching}.

\subsection{Even order}\label{subsec:matching-even}

Let \(n=2k\) and let \(M\) have \(t\) edges. Write
\[
 F(k,t)=\bigl(\binom{k}{2}-t\bigr)\binom{k-1}{2}
       =H(2k)-t\binom{k-1}{2}.
\]

\subsubsection{Upper bound}\label{subsubsec:matching-even-upper}

\begin{figure}[!htbp]
 \centering
 \begin{tikzpicture}[every node/.style={font=\small},line cap=round]
   \draw[proof edge] (0,0) circle[radius=0.99];
   \foreach \j in {0,...,4} {
     \pgfmathsetmacro{\angle}{90-72*\j}
     \coordinate (a\j) at (\angle:0.99);
     \node at (\angle:1.24) {\(a_{\j}\)};
   }
   \draw[proof highlight] (a0)--(a2);
   \draw[proof edge,draw=prooforange,line width=0.85pt] (a1)--(a3);
   \foreach \j in {0,...,4} \node[proof vertex] at (a\j) {};
   \node at (0,-1.62) {Lower cap};
   \begin{scope}[xshift=4.15cm,x=1.05cm,y=2.04cm]
     \foreach \j in {1,2,3,4}
       \draw[black!23,line width=0.5pt] (\j,0)--(\j,1);
     \draw[proof edge] (0,0)--(5,0) (0,1)--(5,1);
     \draw[black!68,densely dashed] (0,0)--(0,1) (5,0)--(5,1);
     \draw[proof highlight] (0,0)--(4,1);
     \draw[proof edge,draw=prooforange,line width=0.85pt] (1,0)--(2,1);
     \fill ({4/3},{1/3}) circle[radius=1.35pt];
     \foreach \j/\rim in {0/0,1/1,2/2,3/3,4/4,5/0} {
       \node[proof vertex] at (\j,0) {};
       \node[proof vertex] at (\j,1) {};
       \node[below] at (\j,0) {\(a_{\rim}\)};
       \node[above] at (\j,1) {\(b_{\rim}\)};
     }
     \node at (2.5,-0.29) {Identify the dashed sides};
   \end{scope}
 \end{tikzpicture}
 \caption{A cap and the unwrapped side for \(k=5\).
 The cap shows the crossing of the diagonals of
 \(a_0,a_1,a_2,a_3\). On the side, \(a_0b_4\) and \(a_1b_2\)
  cross at height \(z=1/3\). Their slopes are \(s=4\) and \(r=1\),
  and their lower endpoints are \(h=1\) step apart. The faint
  vertical segments have slope zero.\figureaidisclosure}
 \label{fig:cylinder}
\end{figure}
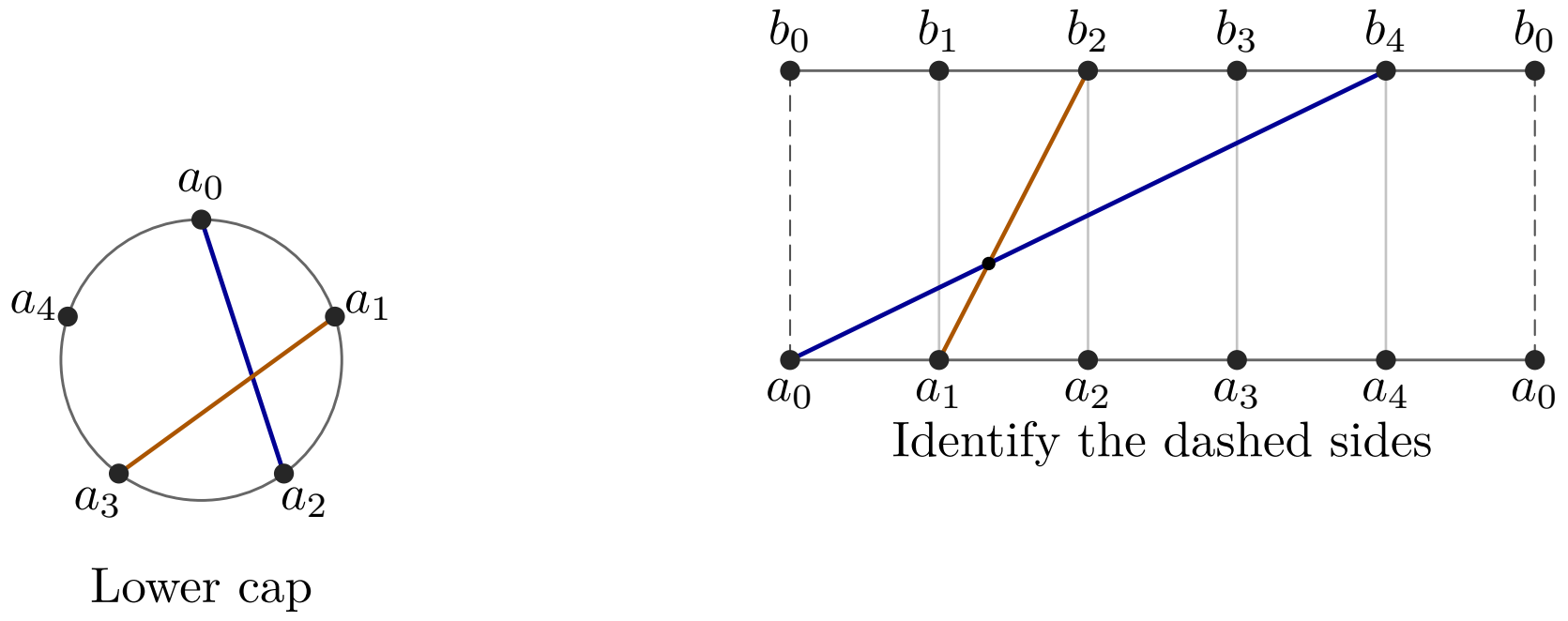

We obtain Mohar's upper bound \cite[Corollary~4]{mohar}
by drawing \(K_{2k}\) with a perfect matching running straight
up the side of a cylinder. Use the cylinder
\((\mathbb R/k\mathbb Z)\times[0,1]\), where the first coordinate
is measured around the rim modulo \(k\) and the second gives
the height. Attach a circular disk to each rim to obtain a
surface homeomorphic to the sphere. Put \(a_i=(i,0)\) and
\(b_i=(i,1)\) for \(0\le i<k\). Draw the edges between
vertices on the same rim as straight chords in its disk.
For the edge \(a_i b_j\), take the unique \(s\in\{0,\ldots,k-1\}\)
with \(s\equiv j-i\pmod k\). At height \(z\in[0,1]\), its
first coordinate is \(i+sz\) modulo \(k\)
(Figure~\ref{fig:cylinder}). The strictly increasing height
makes this a simple arc. Call \(s\) the slope of the edge.
The interiors of chords lie in the caps, and the interiors
of arcs joining the two rims lie on the side. Their
crossings can therefore be counted separately.

Two side edges meet at height \(z\) if their first coordinates
before reduction modulo \(k\) differ by a multiple of \(k\).
Distinct edges of the same slope start at different vertices,
so the difference is constant and nonzero modulo \(k\).
For distinct slopes from the same starting vertex, the
absolute difference at \(z>0\) lies strictly between \(0\)
and \(k\). It remains to count pairs with different slopes
and different starting vertices. Write \(s>r\) for the slopes
and \(a_i,a_{i+h}\) for their respective starting vertices,
where \(1\le h\le k-1\) and the index \(i+h\) is read modulo
\(k\). Using the first coordinates \(i+sz\) and \(i+h+rz\),
we get the difference \(h-(s-r)z\). For \(0\le z\le1\) it
lies strictly between \(-k\) and \(k\), so the only meeting
occurs at \(z=h/(s-r)\), provided this height is at most \(1\).
There is an interior crossing exactly when \(h<s-r\), since
the two slopes are different. If \(h=s-r\), the two edges
meet at their common endpoint on the upper rim.

Thus a crossing pair on the side is specified by the lower
endpoint \(a_i\) of the edge of larger slope and the triple
\(0\le r<r+h<s\le k-1\). The first and last entries recover
the slopes, and the difference of the first two recovers
\(h\). Conversely, every such choice specifies a crossing
pair. There are \(k\binom{k}{3}\) pairs on the side. In each
cap, chords from a common vertex have disjoint interiors.
On any four vertices the diagonals of their convex
quadrilateral are the only pair that crosses. The total
number of crossing pairs is
\[
 k\binom{k}{3}+2\binom{k}{4}
 =\frac{k(k-1)^2(k-2)}{4}=H(2k).
\]
\begin{samepage}
The slope-zero edges \(a_jb_j\) form a perfect matching and
are pairwise disjoint. With \(r=0\), the crossing condition
is \(1\le h<s\le k-1\). For a fixed \(a_jb_j\), each such pair
\((h,s)\) gives the crossing edge of slope \(s\) from
\(a_{j-h}\), with the index read modulo \(k\). Thus each
matching edge belongs to \(\binom{k-1}{2}\) crossing pairs.
\par
\end{samepage}

Where three or more edges meet, take a small disk that meets
only the segments through its center. Choose these disks
disjoint and away from the vertices. Each segment pairs two
boundary points. Any two segments pass through the center
in different directions, so their boundary points alternate.
We can separate the crossing points while retaining exactly
these crossing pairs.

For this purpose, place a new endpoint on a smaller concentric
circle, in a narrow sector about each old endpoint. The
sectors are disjoint. Take them narrow enough that the old
endpoint is on the outer side of the tangent to the smaller
circle at any allowed new endpoint. Then the segment joining
the old endpoint to the new one stays in its sector and
meets the inner disk only at the new endpoint. Join the
paired new endpoints by chords. Choose the chords in turn,
fixing the first endpoint and varying the second within its
sector. For each crossing of two earlier chords, the line
through that crossing and the first endpoint rules out at
most two positions on the circle. Avoiding these finitely many
positions prevents triple crossings. The new endpoints have
the same cyclic order as the old ones, so each pair of joins
crosses once exactly when its endpoints alternate.

This replacement gives one crossing for each counted pair.
The slope-zero edges still have disjoint interiors from one
another, so erasing \(t\) of them removes exactly
\(t\binom{k-1}{2}\) crossings. Any two matchings of size \(t\)
in \(K_{2k}\) are related by relabeling the vertices, so we
may take the erased matching to be \(M\). Projecting from
a point of the sphere off the drawing gives a plane drawing
with \(F(k,t)\) crossings.

\subsubsection{Lower bound}

For \(k\le2\), the upper bound is zero, so equality holds.
Let \(k\ge3\) and put \(d=\binom{k-1}{2}\). The odd-order bound
\eqref{eq:matching-odd-bound} will be used for drawings of
\(K_{n-1}=K_{2(k-1)+1}\). It gives at least \(H(n-1)=d^2\)
crossings between independent edges if, at each vertex,
all crossings between edges incident there involve one
specified edge.

When \(t=0\), delete each vertex in turn from an optimal
polygonal drawing of \(K_n\). In each of the \(n\) resulting
drawings, edges with a common endpoint have disjoint interiors,
as in the original drawing. The odd-order hypothesis therefore
holds at every vertex, with any incident edge playing the
specified role. Each of the at least \(d^2\) crossings
counted in a subdrawing comes from the original drawing.
An original crossing survives in exactly \(n-4\) subdrawings,
since its four endpoints must all be retained. Hence
\[
 \crn(K_n)\ge\frac{n d^2}{n-4}
 =\binom{k}{2}d=H(n),
\]
where \(nd=k(k-1)(k-2)=(n-4)\binom{k}{2}\).

Now let \(t\ge1\). We count crossings in two kinds of drawings
derived from an optimal polygonal drawing \(D\) of \(K_n-M\),
which has \(C=I(D)\) crossings. Deleting one vertex allows us
to restore the missing edges and apply the odd-order bound.
Deleting both ends of a matching edge gives a smaller
even-order graph. We use induction on \(k\), with the planar
cases \(k\le2\) as the base. Assume the lower bound at order
\(2(k-1)\) for every matching size. This includes the empty
matching by the preceding argument.

Fix a vertex \(v\). We extend Felsner's construction for a
perfect matching \cite[Section~3]{felsner} to draw \(K_{n-1}\)
on the other vertices. Take a disk around \(v\) meeting
only the initial segments of its incident edges and containing
no crossings. For each \(ab\in M\) with \(v\notin\{a,b\}\),
the edges \(av,bv\) are present in \(D\), since \(a\) and \(b\)
already have each other as mates. Keep the portions of \(av\)
and \(bv\) outside the disk and join their boundary points
inside it to draw \(ab\). The two portions are disjoint by
optimality of \(D\), so the joined arc is simple. Since \(M\)
is a matching, each edge through \(v\) supplies a portion
to at most one restored edge. Discard the other edges through
\(v\) and the vertex \(v\). Write \(D_v\) for the resulting
drawing.

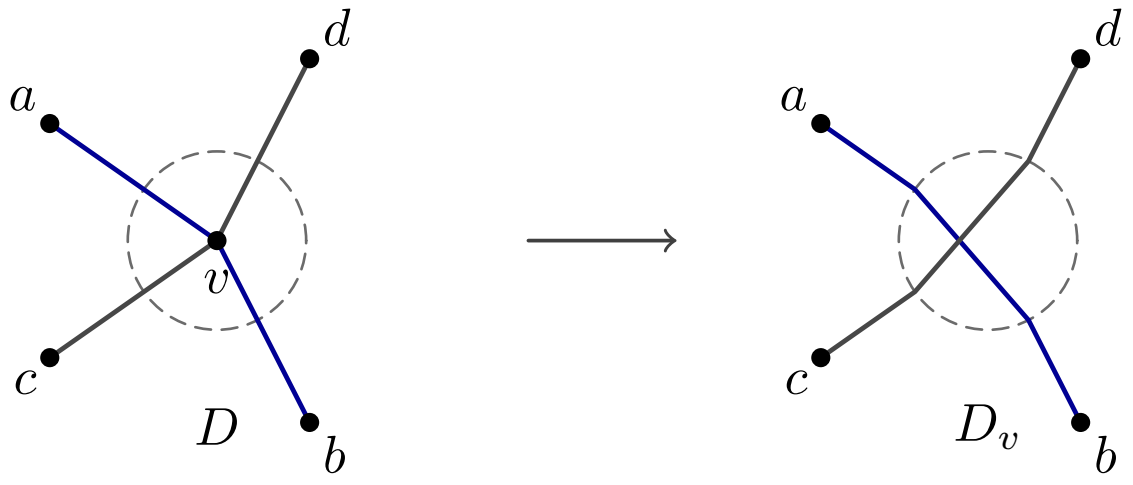
\begin{figure}[!htbp]
 \centering
 \begin{tikzpicture}[line cap=round,every node/.style={font=\small}]
   \foreach \shift in {0,5.1} {
     \begin{scope}[xshift=\shift cm]
       \draw[black!58,densely dashed,line width=0.5pt] (0,0) circle[radius=0.59];
       \foreach \name/\angle in {a/145,d/63,c/215,b/297} {
         \coordinate (\name) at (\angle:1.35);
         \coordinate (\name-in) at (\angle:0.59);
       }
       \ifdim\shift pt=0pt
         \draw[blue!58!black,line width=0.9pt] (a)--(0,0)--(b);
         \draw[black!72,line width=0.9pt] (c)--(0,0)--(d);
         \fill (0,0) circle[radius=1.8pt];
         \node[below] at (0,-0.06) {\(v\)};
         \node at (0,-1.23) {\(D\)};
       \else
         \draw[blue!58!black,line width=0.9pt] (a)--(a-in)--(b-in)--(b);
         \draw[black!72,line width=0.9pt] (c)--(c-in)--(d-in)--(d);
         \node at (0,-1.23) {\(D_v\)};
       \fi
       \foreach \name/\angle/\where in {a/145/above left,d/63/above right,c/215/below left,b/297/below right} {
         \fill (\name) circle[radius=1.8pt];
         \node[\where,inner sep=2.3pt] at (\name) {\(\name\)};
       }
     \end{scope}
   }
   \draw[->,black!75,line width=0.7pt] (2.06,0)--(3.04,0);
 \end{tikzpicture}
 \caption{Restoring \(ab\) and \(cd\) through \(v\). Keep the
 four edge portions outside the dashed disk and join their ends
 in pairs inside it. The two joins cross because their boundary
 points alternate.\figureaidisclosure}
 \label{fig:restore}
\end{figure}

Use the disk joins from Section~\ref{subsubsec:matching-even-upper}
to keep \(D_v\) polygonal, with at most one crossing per pair of
joins and no triple crossings (Figure~\ref{fig:restore}).

\begin{samepage}
All the missing edges on the remaining vertices have been
restored, so \(D_v\) draws \(K_{n-1}\). Two surviving edges
at a common vertex have disjoint interiors as in \(D\).
The restored edges form a matching. Thus at each vertex
either there are no crossings between incident edges or
every such crossing involves the unique restored edge at
that vertex. This is the \(t=0\) drawing hypothesis in
Section~\ref{subsubsec:matching-evaluations}, so
\eqref{eq:matching-odd-bound} gives
\[
 I(D_v)\ge H(n-1)=\binom{k-1}{2}^{\!2}=d^2.
\]
\end{samepage}

If \(v\) is covered, its matching edge disappears with it
and there are \(t-1\) joins in the disk. If \(v\) is
uncovered, there are \(t\). Each pair contributes at most
one crossing. Since \(M\) covers \(2t\) vertices, the total
number of crossings inside the disks of the drawings \(D_v\)
is at most
\begin{equation}\label{eq:added}
 \begin{aligned}
 A&=(n-2t)\binom{t}{2}+2t\binom{t-1}{2}\\
  &=n\binom{t}{2}-2t(t-1)=(n-4)\binom{t}{2}.
 \end{aligned}
\end{equation}
For each \(ab\in M\), delete both endpoints and their incident
edges from \(D\). Write \(D_{ab}\) for this subdrawing and
\(C_{ab}\) for its crossing count. The other \(t-1\) edges
of \(M\) form the matching missing from \(K_{2(k-1)}\)
in \(D_{ab}\). By induction, its crossing number is at
least \(F(k-1,t-1)\), so \(C_{ab}\ge F(k-1,t-1)\).

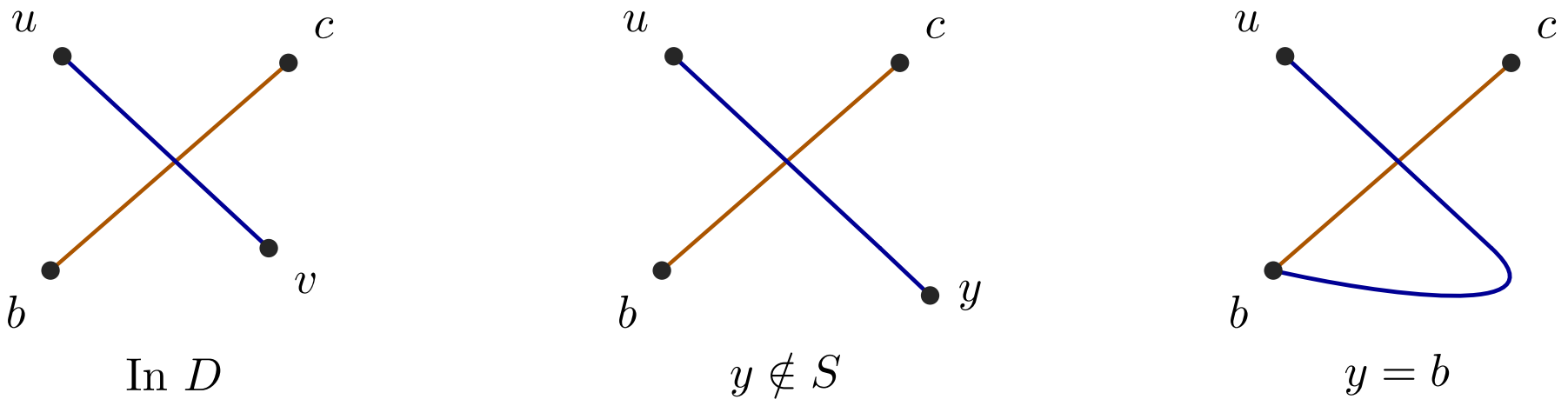
\begin{figure}[!htbp]
 \centering
 \begin{tikzpicture}[every node/.style={font=\small},line cap=round]
   \foreach \offset/\stage in {0/0,4.65/1,9.3/2} {
     \begin{scope}[xshift=\offset cm]
       \coordinate (u) at (-0.85,0.82);
       \coordinate (v) at (0.72,-0.64);
       \coordinate (b) at (-0.94,-0.81);
       \coordinate (c) at (0.87,0.77);
       \draw[proof edge,draw=prooforange,line width=0.85pt] (b)--(c);
       \draw[proof highlight] (u)--(v);
       \node[proof vertex,label=above left:\(u\)] at (u) {};
       \node[proof vertex,label=above right:\(c\)] at (c) {};
       \ifcase\stage
         \node[proof vertex,label=below right:\(v\)] at (v) {};
         \node[proof vertex,label=below left:\(b\)] at (b) {};
         \node at (0,-1.60) {In \(D\)};
       \or
         \coordinate (y) at (1.10,-1.00);
         \draw[proof highlight] (v)--(y);
         \node[proof vertex,label=right:\(y\)] at (y) {};
         \node[proof vertex,label=below left:\(b\)] at (b) {};
         \node at (0,-1.60) {\(y\notin S\)};
       \or
         \draw[proof highlight] (v) to[out=-43,in=-13,looseness=1.25] (b);
         \node[proof vertex,label=below left:\(b\)] at (b) {};
         \node at (0,-1.60) {\(y=b\)};
       \fi
     \end{scope}
   }
 \end{tikzpicture}
 \caption{Following a crossing of \(uv\) and \(bc\) after
 deleting \(v\). If \(u\) has a mate \(y\), the blue portion
 at the crossing becomes part of \(uy\). The middle panel gives
 an independent crossing in \(D_v\), with \(y\) outside
 \(S=\{u,v,b,c\}\). The right panel gives a crossing between
 edges incident at \(b=y\).\figureaidisclosure}
 \label{fig:restored-crossing}
\end{figure}

Fix a crossing in \(D\) and let \(S\) be the set of its
four endpoints. If \(v\notin S\), both edges survive in
\(D_v\), so this crossing contributes to \(I(D_v)\) for
each of the \(n-4\) choices of \(v\) outside \(S\).
If \(v\in S\), let \(uv\) be the edge at the crossing
that meets \(v\). The other edge survives. The portion
of \(uv\) at the crossing is outside the disk. It survives
exactly when \(u\) has a mate \(y\), since the construction
then uses that portion in \(uy\). The presence of \(uv\)
in \(D\) ensures \(y\ne v\). Thus the crossing contributes
to \(I(D_v)\) exactly when \(u\) has a mate \(y\notin S\)
(Figure~\ref{fig:restored-crossing}).

For each endpoint \(u\in S\), exactly one choice of
\(v\in S\) deletes the opposite end of the crossing edge
through \(u\). Thus every matching edge with one end in
\(S\) and one outside contributes once to \(\sum_v I(D_v)\)
in addition to the \(n-4\) contributions above. The crossing
survives in \(D_{ab}\) exactly when both ends of \(ab\)
are outside \(S\). These two conditions on a matching
edge are disjoint, so the crossing contributes at most
\(n-4+t\) times to \(\sum_v I(D_v)+\sum_{ab\in M}C_{ab}\).

Each edge portion outside the disk is used at most once
in \(D_v\), and \(D_{ab}\) is obtained by deletion alone.
Thus every crossing in the combined sum either comes from
\(D\) as counted above or lies in one of the disks counted
in \eqref{eq:added}. In particular,
\[
 nd^2+tF(k-1,t-1)
 \le \sum_v I(D_v)+\sum_{ab\in M}C_{ab}
 \le (n-4+t)C+A.
\]
Using \(n-4=2(k-2)\), \(\binom{k}{2}=d+k-1\), and
\(\binom{k-2}{2}=d-(k-2)\), we obtain
\[
 \begin{aligned}
 F(k-1,t-1)-F(k,t)
 &= (d-t+1)\bigl(d-(k-2)\bigr)-d(d+k-1-t)\\
 &= -(n-4)d+(k-2)(t-1).
 \end{aligned}
\]
Multiplying the difference by \(t\) and using
\(nd=(n-4)\binom{k}{2}\) and \(A=t(k-2)(t-1)\) gives
\[
 \begin{aligned}
 nd^2+tF(k-1,t-1)-A
 &= (n-4)\bigl(\binom{k}{2}-t\bigr)d+tF(k,t)\\
 &= (n-4+t)F(k,t).
 \end{aligned}
\]
The inequality for the combined sum therefore gives
\((n-4+t)C\ge (n-4+t)F(k,t)\). Since \(k\ge3\), we may
divide by the positive factor \(n-4+t\). This proves
the lower bound \(C\ge F(k,t)\).

\subsection{Harborth's multipartite conjecture}
\label{subsec:harborth}

For \(n\ge2\), let \(q=n-2t\) be the number of singleton parts and
let \(E_4\) count sets of four vertices in distinct parts.
Inclusion--exclusion over the \(t\) deleted pairs gives
\(E_4=\binom{n}{4}-t\binom{n-2}{2}+\binom{t}{2}\).
Each part size \(a\) is at most two, so the terms containing
\(\lfloor(a-1)/2\rfloor\) vanish. For the remaining pair terms, the
sum of the products of the part sizes is \(4\binom{t}{2}\),
\(2tq\), or \(\binom{q}{2}\) according as the two parts have sizes
\((2,2)\), \((2,1)\), or \((1,1)\). Separating these three types
in Harborth's bound \(B\) gives \cite[Theorem~2.1]{clancy}
\[
 \begin{aligned}
  8B={}&3E_4+3\binom{\lfloor q/2\rfloor}{2}
       -4\lfloor q/2\rfloor\binom{t}{2}\\
      &-2tq\left\lfloor\frac{q-1}{2}\right\rfloor
       -\binom{q}{2}\left\lfloor\frac{q-2}{2}\right\rfloor .
 \end{aligned}
\]
If \(n=2k+\varepsilon\), where \(\varepsilon\in\{0,1\}\), the three
floors involving \(q\) equal \(k-t\), \(k-t-1+\varepsilon\), and
\(k-t-1\), respectively. Substituting and simplifying gives the two
values in Theorem~\ref{thm:matching}. For \(n=1\), the bound is
zero directly.
\section{Deleting a Hamiltonian cycle}\label{sec:cycle}

The drawings of Guy and Hill give the upper bounds in
Theorem~\ref{thm:cycle} \cite{guy-hill}. For \(3\le n\le6\)
the bounds are zero and hence exact. For larger orders,
it suffices to prove the lower bounds at odd order.

\subsection{Reduction to odd order}

\begin{figure}[!htbp]
 \centering
 \begin{tikzpicture}[every node/.style={font=\small},>=stealth]
   \foreach \offset/\stage in {0/0,4.9/1,9.8/2} {
     \begin{scope}[xshift=\offset cm]
       \foreach \j in {0,...,7} {
         \pgfmathsetmacro{\angle}{90-45*\j}
         \coordinate (v\j) at (\angle:1.04);
       }
       \draw[proof missing] (v1)--(v2)--(v3)--(v4)--(v5)--(v6)--(v7);
       \ifcase\stage
         \draw[proof missing] (v1)--(v0)--(v7);
         \draw[proof highlight] (v1)--(v7);
         \node[proof vertex,label=above:\(r\)] at (v0) {};
         \node at (0,-1.54) {\(\overline{C_8}\)};
       \or
         \draw[proof highlight] (v1)--(v7);
         \node at (0,-1.54) {\(\overline{C_8}-r\)};
       \or
         \draw[proof missing] (v1)--(v7);
         \node at (0,-1.54) {\(\overline{C_7}\)};
       \fi
       \foreach \j in {1,...,7} \node[proof vertex] at (v\j) {};
       \node[above right,inner sep=2pt] at (v1) {\(p\)};
       \node[above left,inner sep=2pt] at (v7) {\(q\)};
     \end{scope}
   }
   \draw[->,black!65] (1.50,0)--(3.40,0);
   \node[above] at (2.45,0) {Delete \(r\)};
   \draw[->,black!65] (6.40,0)--(8.30,0);
   \node[above] at (7.35,0) {Delete \(pq\)};
 \end{tikzpicture}
 \caption{Reducing \(\overline{C_8}\) to \(\overline{C_7}\).
 The dashed segments mark missing edges. After deleting \(r\),
 \(pq\) is still present. Erasing it makes the missing edges form
 the Hamiltonian cycle \(C_7\), giving the graph drawn by \(D'_r\).\figureaidisclosure}
 \label{fig:cycle-deletion}
\end{figure}
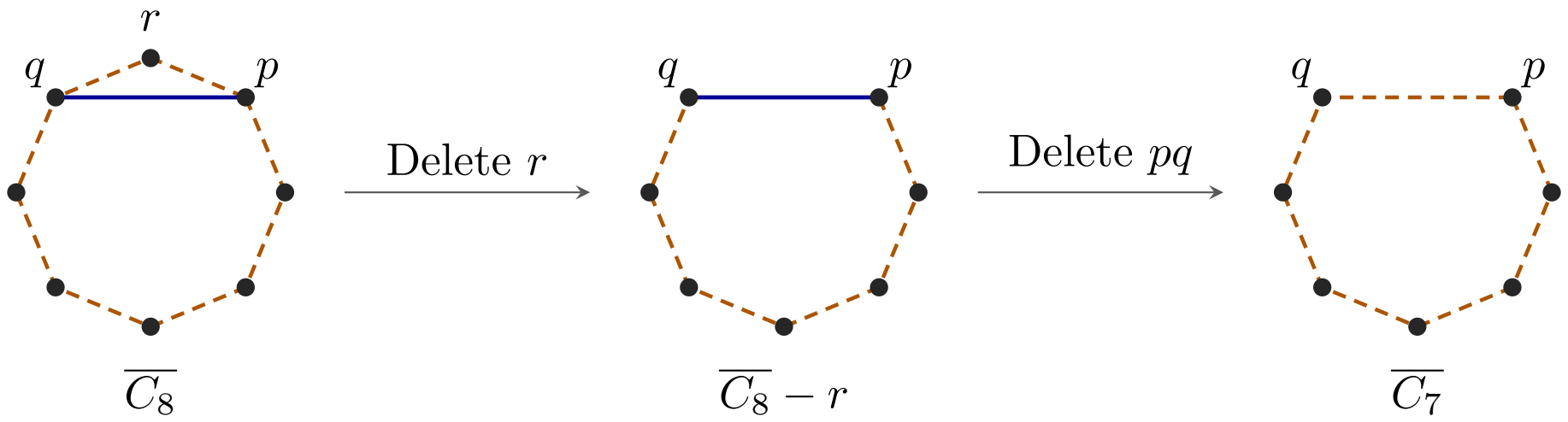

Guy observed that equality at an odd order gives equality at
the next even order \cite[pp.~121--122]{guy-crossing}.
Let \(n\ge8\) be even and take an optimal drawing \(D\) of
\(\overline{C_n}\). For a vertex \(r\) of \(C_n\), let \(p,q\)
be its two neighbors on \(C_n\). The graph \(C_n-r\) is a path
with ends \(p,q\). Adding \(pq\) to this path gives a Hamiltonian
cycle \(C_{n-1}\) in the complete graph on the remaining vertices.
Since \(p,q\) are nonconsecutive in \(C_n\), \(pq\) is
present in \(\overline{C_n}\). Taking complements on the
surviving vertices gives
\[
 \overline{C_n}-r=\overline{C_n-r}=\overline{C_{n-1}}+pq,
\]
where \(+pq\) denotes adding the edge \(pq\). Form \(D'_r\)
by deleting \(r\), its incident edges, and the edge \(pq\)
from \(D\). This draws exactly \(\overline{C_{n-1}}\)
(Figure~\ref{fig:cycle-deletion}).

By optimality, each crossing of \(D\) is between independent
edges, and the same holds in each subdrawing \(D'_r\).
In particular \(I(D'_r)\ge\crn(\overline{C_{n-1}})\).
A crossing of \(D\) can survive only when \(r\) is outside its
four endpoints. Deleting \(pq\) may also remove that crossing,
so it survives in at most \(n-4\) of the drawings \(D'_r\).
Deletion creates no crossings. Summing over \(r\) gives
\[
 n\crn(\overline{C_{n-1}})\le\sum_{r\in V(C_n)} I(D'_r)
 \le(n-4)I(D)=(n-4)\crn(\overline{C_n}).
\]
The lower bound at the odd order \(n-1\) is
\((n-4)^2(n-6)^2/64\). Multiplying it by \(n/(n-4)\)
gives the required even-order lower bound \(n(n-4)(n-6)^2/64\).

The proof uses two additional ingredients. First, we
choose labels so that a symmetric quadratic polynomial vanishes
on a pair of distinct vertex labels exactly when they label the
endpoints of an edge of \(C_n\). Second, we construct partitions
by switching consecutive blocks along \(C_n\), producing enough
local polynomial tests to apply Lemma~\ref{lem:order}.

\subsection{Odd order}

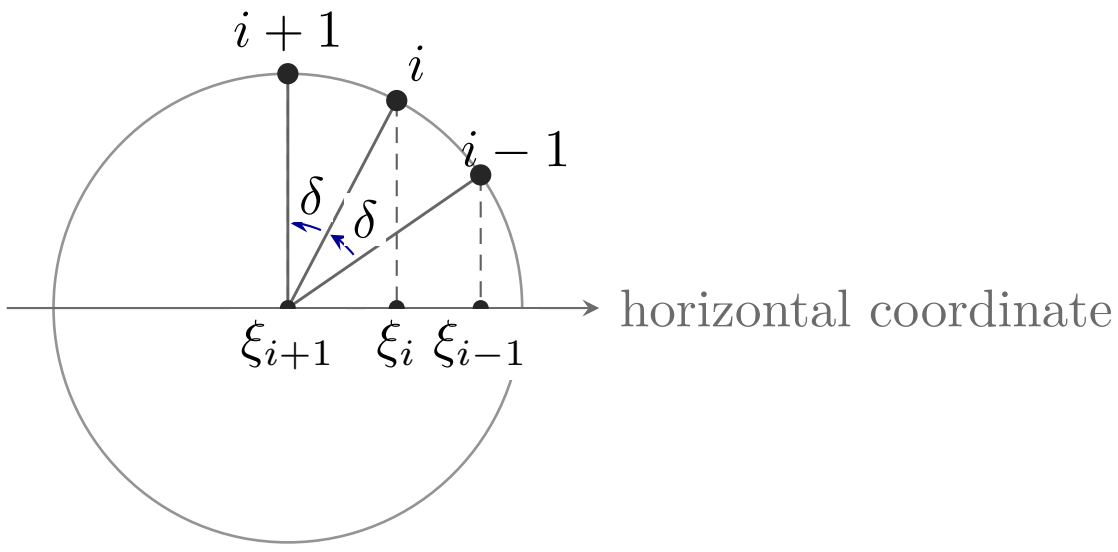
\begin{figure}[!htbp]
 \centering
 \begin{tikzpicture}[every node/.style={font=\small},>=stealth]
   \coordinate (origin) at (0,0);
   \draw[black!42,line width=0.5pt] (0,0) circle[radius=1.55];
   \draw[->,black!58] (-1.86,0)--(2.06,0) node[right] {horizontal coordinate};
   \foreach \step/\subscript in {-1/{i-1},0/{i},1/{i+1}} {
      \pgfmathsetmacro{\angle}{(2.25+\step)*360/13}
     \coordinate (q\step) at (\angle:1.55);
     \coordinate (proj\step) at (q\step |- origin);
     \draw[proof edge] (origin)--(q\step);
     \draw[black!62,densely dashed] (q\step)--(proj\step);
     \node[proof vertex] at (q\step) {};
     \node[proof vertex,minimum size=3pt] at (proj\step) {};
     \node at (\angle:1.83) {\(\subscript\)};
     \node[below,inner sep=2pt,fill=white] at (proj\step) {\(\xi_{\subscript}\)};
   }
   \draw[->,proofblue] (39:0.56) arc[start angle=39,end angle=60,radius=0.56];
   \draw[->,proofblue] (67:0.56) arc[start angle=67,end angle=88,radius=0.56];
   \node[inner sep=1.5pt,fill=white] at (49:0.78) {\(\delta\)};
   \node[inner sep=1.5pt,fill=white] at (78:0.76) {\(\delta\)};
 \end{tikzpicture}
 \caption{Three consecutive vertices on the unit circle, with angular
 step \(\delta\). Their horizontal coordinates are the labels
 \(\xi_{i-1},\xi_i,\xi_{i+1}\). The two outside rays are at angles
 \(a-\delta\) and \(a+\delta\) from the positive horizontal axis,
 where \(a=\theta+i\delta\).\figureaidisclosure}
 \label{fig:cosine-labels}
\end{figure}

Let \(n=2k+3\), where \(k\ge2\), and let \(D\) be an optimal
polygonal drawing of \(\overline{C_n}\). Number the vertices
from \(1\) to \(n\) in their order on \(C_n\), reading indices
modulo \(n\).
Take the horizontal coordinates of equally spaced points
on the unit circle, with angular step \(\delta=2\pi/n\) and
offset \(\theta=\delta/4\). The label of vertex \(i\) is
\(\xi_i=\cos(\theta+i\delta)\) (Figure~\ref{fig:cosine-labels}).
If two angles have the same cosine, their difference or their
sum is a multiple of \(2\pi\). At distinct vertices the
difference \((i-j)\delta\) is not such a multiple. The sum is
\((i+j+\tfrac12)\delta\), and \(i+j+\tfrac12\) cannot be a
multiple of \(n\). Thus all labels are distinct.

At vertex \(i\), put \(a=\theta+i\delta\). The cosine addition
formulas give \(\xi_{i\pm1}=\cos a\cos\delta\mp\sin a\sin\delta\).
Adding these expressions and multiplying them gives
\[
 \begin{aligned}
 \xi_{i-1}+\xi_{i+1}&=2(\cos\delta)\xi_i,\\
 \xi_{i-1}\xi_{i+1}&=\cos^2 a\cos^2\delta-\sin^2 a\sin^2\delta\\
                  &=\cos^2 a-(\cos^2 a+\sin^2 a)\sin^2\delta
                    =\xi_i^2-\sin^2\delta.
 \end{aligned}
\]
Define
\[
 B(x,u)=u^2-2(\cos\delta)xu+x^2-\sin^2\delta.
\]
The coefficient of \(u\) at \(x=\xi_i\) is the negative
of the sum above, and the constant term is the product.
Thus \(B(\xi_i,u)=(u-\xi_{i-1})(u-\xi_{i+1})\).
Since \(B\) is symmetric, \(K(x,u)=(x-u)B(x,u)\) is
antisymmetric. It vanishes at the label pair of every
edge of \(C_n\) in either order.

If \(ij\) is an edge of \(\overline{C_n}\), the index \(j\)
differs from \(i,i-1,i+1\). Thus the three factors
\(\xi_i-\xi_j,\ \xi_j-\xi_{i-1},\ \xi_j-\xi_{i+1}\)
of \(K(\xi_i,\xi_j)\) are all nonzero.

Set \(d=k-2\) and \(V=\mathcal S_d\). Let \(\mathcal U_+\)
and \(\mathcal U_-\) be the subspaces of \(V\otimes V\)
that are symmetric and antisymmetric under exchange of the
two variable pairs, respectively. Every polynomial in
either subspace is symmetric within each pair. In the
product test of Lemma~\ref{lem:dimension}, the factors
\(K(x,u)\) and \(K(y,v)\) give the zeros on edges of \(C_n\)
in the corresponding pairs. In each variable
the two members of the subspaces contribute degree at most
\(2d\), the corresponding \(K\) contributes at most three,
and \(\Delta\) contributes two. The total is at most
\(2d+3+2=n-2\). Since \(D\) is optimal,
\(I(D)=\crn(\overline{C_n})\), and
Lemma~\ref{lem:dimension} gives
\begin{equation}\label{eq:cycle-dimension}
 \dim E(\mathcal U_+)+\dim E(\mathcal U_-)\le\crn(\overline{C_n}).
\end{equation}
Suppose that the evaluation map \(E\) for \(D\) vanishes on
a nonzero polynomial in one of the two subspaces. Choose such
a polynomial \(P\) of least degree in \(x\). It vanishes at
each pair in \(\mathcal T\) in both orders and all orientations.

\subsubsection{Isolating a vertex}

Fix a vertex \(r\). We will use two vertex sets \(U,W\)
in \eqref{eq:cycles} that meet only at \(r\).
The terms at independent pairs vanish because \(P=0\)
on \(\mathcal T\) and \(J=0\) on the other independent
pairs. Any remaining pair of edges must therefore meet
at \(r\). Varying the two sets changes which pairs of
neighbors of \(r\) appear in the sum.

Write the path left by removing \(r\) from \(C_n\) in the order
\[
 p,\ a_1,b_1,\ a_2,b_2,\ \ldots,\ a_k,b_k,\ q.
\]
The path ends \(p,q\) are the neighbors of \(r\) on \(C_n\).
Thus \(rp,rq\) are missing in \(\overline{C_n}\), and the
set \(N\) of neighbors of \(r\) in \(\overline{C_n}\) consists
of the \(2k\) internal vertices of the path. The polynomial
we will test at \(r\) is \(P_r(u,v)=P(\xi_r,u,\xi_r,v)\).

Start with the partition \((A,B_0)\) of \(N\), where
\(A=\{a_1,\ldots,a_k\}\) and \(B_0=\{b_1,\ldots,b_k\}\).
Consecutive vertices of \(N\) along the path lie in opposite
parts. To get a new partition, choose a nonempty consecutive
block from one of the two lists
\begin{equation}\label{eq:pairings}
 (a_1,b_1),\ldots,(a_k,b_k)
 \qquad\text{and}\qquad
 (b_1,a_2),\ldots,(b_{k-1},a_k).
\end{equation}
and move every vertex in the chosen block to the opposite
part. Each pair has one vertex in \(A\) and one in \(B_0\),
and the pairs in either list are disjoint. Thus the new
parts still have size \(k\). Write \((S,T)\) for a partition
obtained in this way or for the initial partition.
Put \(p\) opposite \(a_1\) and \(q\) opposite \(b_k\), so
the missing edges \(pa_1,b_kq\) run between the two parts.
Let \(X\) be the subset of \(\{p,q\}\) placed with \(S\) and
\(Y\) the subset placed with \(T\). The two sets
\[
 U=\{r\}\cup S\cup X,\qquad W=\{r\}\cup T\cup Y
\]
meet only at \(r\), since \(S,T,X,Y\) are disjoint.

To apply \eqref{eq:cycles} we need to know the missing
edges inside \(U\) and \(W\). Consider first an edge of \(C_n\)
with both ends in \(N\). Its ends start in different parts.
They end in the same part exactly when one switches and
the other stays. The switched vertices form a consecutive
interval along the path, so this can happen only at its
two boundaries. The resulting edge lies in the part of
its unswitched endpoint.

\begin{samepage}
\emph{Blocks from the first list.}
Switch \((a_i,b_i)\) for \(\alpha\le i\le\beta\), where
\(1\le\alpha\le\beta\le k\). If \(\alpha>1\), the switched
\(a_\alpha\) and the unswitched \(b_{\alpha-1}\) both end
up in \(T\), giving the left boundary edge. If \(\beta<k\),
the switched \(b_\beta\) and the unswitched \(a_{\beta+1}\)
both end up in \(S\), giving the right boundary edge.
The vertex \(p\) is in \(X\) exactly when \(a_1\) switches,
which means \(\alpha=1\). The vertex \(q\) is in \(Y\)
exactly when \(b_k\) switches, which means \(\beta=k\).
Switching the entire first list interchanges \(A,B_0\).
Every vertex in \(N\) switches, leaving no boundary edge
within \(N\).
\par
\end{samepage}

\emph{Blocks from the shifted list.}
Switch \((b_i,a_{i+1})\) for \(\alpha\le i\le\beta\), where
\(1\le\alpha\le\beta\le k-1\). At the left boundary the
switched \(b_\alpha\) joins the unswitched \(a_\alpha\) in
\(S\). At the right boundary the switched \(a_{\beta+1}\)
joins the unswitched \(b_{\beta+1}\) in \(T\). Both boundaries
are present even for the entire shifted list, when the edges
are \(a_1b_1\) in \(S\) and \(a_kb_k\) in \(T\).
The vertices \(a_1,b_k\) are outside every shifted block and
stay in \(S,T\), respectively. Hence \(X=\{q\}\) and
\(Y=\{p\}\) throughout this case.

\begin{figure}[!htbp]
 \centering
 \begin{tikzpicture}[
   x=0.64cm,y=0.61cm,every node/.style={font=\small},
   first/.style={circle,fill=proofblue,inner sep=0pt,minimum size=5pt},
   second/.style={rectangle,draw=black!82,fill=white,inner sep=0pt,
                  minimum size=4.8pt,line width=0.6pt}]
   \begin{scope}
     \node[anchor=west] at (-0.32,5.87) {(a) Switching in the shifted list};
     \foreach \vertexname [count=\i from 0] in {p,a_1,b_1,a_2,b_2,a_3,b_3,a_4,b_4,a_5,b_5,q}
       \node at (\i,4.90) {\(\vertexname\)};
     \node[left] at (-0.20,4.24) {Before};
     \node[left] at (-0.20,3.16) {Two pairs};
     \draw[black!65,line width=0.55pt] (0,4.24)--(11,4.24);
     \foreach \i in {1,3,5,7,9,11} \node[first] at (\i,4.24) {};
     \foreach \i in {0,2,4,6,8,10} \node[second] at (\i,4.24) {};
     \fill[proofblue!8] (3.69,2.66) rectangle (7.31,3.47);
     \draw[black!65,line width=0.55pt] (0,3.16)--(11,3.16);
     \draw[proof highlight,line width=1pt] (3,3.16)--(4,3.16);
     \draw[proof edge,draw=prooforange,line width=1pt] (7,3.16)--(8,3.16);
     \foreach \i in {1,3,4,6,9,11} \node[first] at (\i,3.16) {};
     \foreach \i in {0,2,5,7,8,10} \node[second] at (\i,3.16) {};
     \foreach \i in {4,6} {
       \pgfmathsetmacro{\j}{\i+1}
       \draw[black!62,line width=0.45pt] (\i,2.78)--(\i,2.61)--(\j,2.61)--(\j,2.78);
     }
     \node[align=center] at (5.5,2.06) {Pairs \((b_2,a_3)\) and \((b_3,a_4)\)};
     \node[left] at (-0.20,1.15) {Entire list};
     \fill[proofblue!8] (1.69,0.87) rectangle (9.31,1.43);
     \draw[black!65,line width=0.55pt] (0,1.15)--(11,1.15);
     \draw[proof highlight,line width=1pt] (1,1.15)--(2,1.15);
     \draw[proof edge,draw=prooforange,line width=1pt] (9,1.15)--(10,1.15);
     \foreach \i in {1,2,4,6,8,11} \node[first] at (\i,1.15) {};
     \foreach \i in {0,3,5,7,9,10} \node[second] at (\i,1.15) {};
     \node[first] at (2.62,0.24) {};
     \node[anchor=west,inner sep=1.5pt] at (2.81,0.24) {part \(S\)};
     \node[second] at (6.35,0.24) {};
     \node[anchor=west,inner sep=1.5pt] at (6.56,0.24) {part \(T\)};
   \end{scope}
   \begin{scope}[shift={(17.5,3.42)}]
     \node at (0,2.45) {(b) Sets for the two edge chains};
     \draw[proof edge] (-1.32,0) ellipse[x radius=1.29cm,y radius=1.12cm];
     \draw[proof edge] (1.32,0) ellipse[x radius=1.29cm,y radius=1.12cm];
     \node at (-1.67,1.29) {\(U\)};
     \node at (1.67,1.29) {\(W\)};
     \coordinate (j) at (-2.37,0.32);
     \coordinate (ell) at (2.37,0.32);
     \coordinate (q) at (-2.25,-0.88);
     \coordinate (p) at (2.25,-0.88);
     \draw[proof highlight] (j)--(0,0)--(ell);
     \draw[proof missing] (q)--(0,0)--(p);
     \foreach \name in {j,ell,q,p} \node[proof vertex] at (\name) {};
     \node[proof vertex] at (0,0) {};
     \node[above,inner sep=2pt] at (0,0) {\(r\)};
     \node[above,inner sep=2pt] at (j) {\(j\in S\)};
     \node[above,inner sep=2pt] at (ell) {\(\ell\in T\)};
     \node[below,inner sep=2pt] at (-1.88,-0.82) {\(q\in X\)};
     \node[below,inner sep=2pt] at (1.88,-0.82) {\(p\in Y\)};
   \end{scope}
 \end{tikzpicture}
 \caption{Switching blocks for \(k=5\). In (a), the two shaded
 pairs in the middle row give boundary edges \(a_2b_2\) in
 \(S\) and \(a_4b_4\) in \(T\). The bottom row switches the
 entire shifted list, giving \(a_1b_1\) in \(S\) and \(a_5b_5\)
 in \(T\). In (b), only \(r\) belongs to both \(U\) and \(W\).
  The solid edges from \(r\) go to \(j\in S\) and \(\ell\in T\).
  The dashed segments mark the missing edges \(rq,rp\).\figureaidisclosure}
 \label{fig:cycle-switch}
\end{figure}
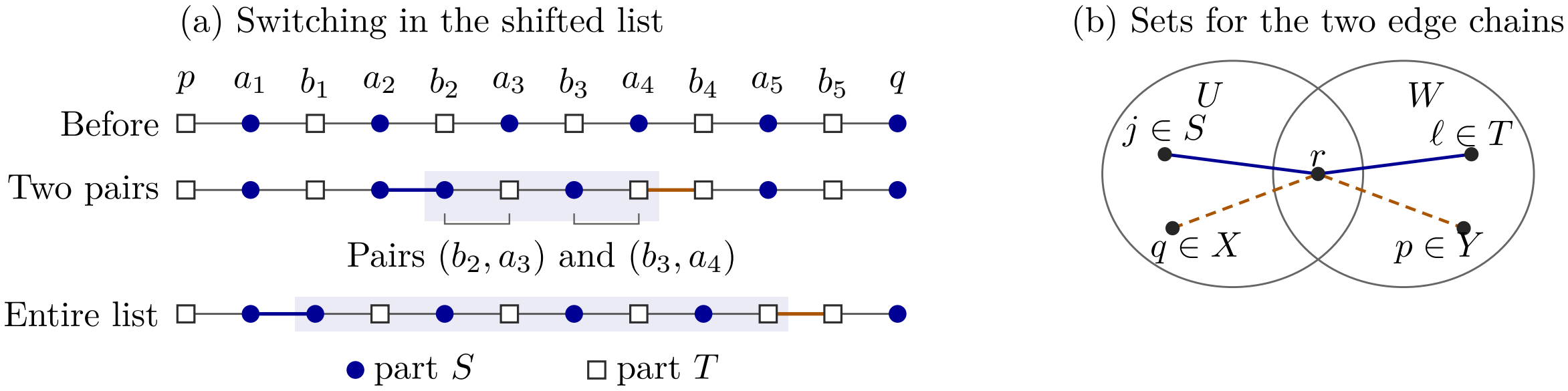

In every row of Table~\ref{tab:cycle-blocks}, \(S,T\) have
at most one missing edge each. If \(S\) has a missing
edge, then \(X\ne\varnothing\). If \(T\) has one, then
\(Y\ne\varnothing\). The extra vertex in the relevant set
will allow a degree-one correction for the boundary edge.
The edges \(pa_1,b_kq\) of \(C_n\) run between the parts,
and \(pq\) is present in the complement. Thus the missing
edges inside \(U\) consist of the boundary edge in \(S\),
if any, and the edges joining \(r\) to \(X\). Inside \(W\)
they consist of the boundary edge in \(T\), if any, and
the edges joining \(r\) to \(Y\)
(Figure~\ref{fig:cycle-switch}).

\begin{table}[!htbp]
 \centering
 \small
 \renewcommand{\arraystretch}{1.2}
 \begin{tabular}{@{}lcccc@{}}
  \hline
  Switched block & \(X\) & \(Y\) & Missing edge in \(S\) & Missing edge in \(T\) \\
  \hline
  None & \(\{q\}\) & \(\{p\}\) & None & None \\
  First list, \(\alpha>1,\ \beta<k\)
    & \(\{q\}\) & \(\{p\}\) & \(b_\beta a_{\beta+1}\) & \(b_{\alpha-1}a_\alpha\) \\
  First list, \(\alpha=1,\ \beta<k\)
    & \(\{p,q\}\) & \(\varnothing\) & \(b_\beta a_{\beta+1}\) & None \\
  First list, \(\alpha>1,\ \beta=k\)
    & \(\varnothing\) & \(\{p,q\}\) & None & \(b_{\alpha-1}a_\alpha\) \\
  Entire first list
    & \(\{p\}\) & \(\{q\}\) & None & None \\
  Shifted list, any block
    & \(\{q\}\) & \(\{p\}\) & \(a_\alpha b_\alpha\) & \(a_{\beta+1}b_{\beta+1}\) \\
  \hline
 \end{tabular}
 \caption{The placement of \(p,q\) in \(X,Y\) and the possible
 missing edge in each of \(S,T\) for the switches in
 \eqref{eq:pairings}.}
 \label{tab:cycle-blocks}
\end{table}

\begin{samepage}
Fix one of these partitions. In the sum over \(U,W\), the
weight at \(j\in S\) has denominator
\((\xi_j-\xi_r)p_S'(\xi_j)p_X(\xi_j)\).
We want to cancel the factors coming from \(r\) and \(X\)
by inserting a polynomial \(K_U(x,u)\) with
\(K_U(\xi_r,u)=(\xi_r-u)p_X(u)\).
We also need \(K_U\) to vanish on the missing edges inside
\(U\). To meet both requirements, start with the symmetric
polynomial \(p_X(x)p_X(u)/p_X(\xi_r)\), which equals \(p_X(u)\)
at \(x=\xi_r\). A multiple of \((x-\xi_r)(u-\xi_r)\)
can correct its value at a missing edge inside \(S\)
while keeping the value at \(x=\xi_r\).
\par
\end{samepage}

If \(S\) has no missing edge, put \(\mu_U=0\). If \(ij\) is
the missing edge in \(S\), put
\[
 \mu_U=\frac{p_X(\xi_i)p_X(\xi_j)}
 {p_X(\xi_r)(\xi_i-\xi_r)(\xi_j-\xi_r)}.
\]
The denominator is nonzero because \(r\) is outside \(S\cup X\)
and the labels are distinct. Set
\[
 K_U(x,u)=(x-u)\left(
  \frac{p_X(x)p_X(u)}{p_X(\xi_r)}
  -\mu_U(x-\xi_r)(u-\xi_r)
 \right).
\]
If \(ij\) is missing inside \(S\), the two terms in
parentheses agree at \((\xi_i,\xi_j)\) by the definition
of \(\mu_U\). At \(x=\xi_r\) the correction vanishes and
the first term becomes \(p_X(u)\), so \(K_U(\xi_r,u)\)
has the desired value and vanishes at every label in \(X\).
The parenthesized polynomial is symmetric and \(x-u\) is
antisymmetric. Thus \(K_U\) is antisymmetric and has the
required zeros in both orders of each missing edge.

The product in parentheses has degree \(|X|\) in each
variable, with \(p_X=1\) when \(X=\varnothing\). If the
correction is needed, then \(|X|\ge1\) by
Table~\ref{tab:cycle-blocks}, and its degree is one
in each variable. Multiplying by \(x-u\) gives degree
at most \(|X|+1\) in each variable. Define \(K_W\) by the
same formula with \(W,T,Y\) in place of \(U,S,X\).
It is antisymmetric, vanishes at the missing edges inside
\(W\), has degree at most \(|Y|+1\) in each variable, and
satisfies \(K_W(\xi_r,v)=(\xi_r-v)p_Y(v)\).

Apply Lemma~\ref{lem:polynomial-test} to
\(\Psi=P(x,u,y,v)K_U(x,u)K_W(y,v)\). The degrees in \(x,u\)
are at most \(d+|X|+1=k-1+|X|=|U|-2\), since \(U\)
contains \(r\), the \(k\) vertices of \(S\), and \(X\).
The degrees in \(y,v\) are at most \(d+|Y|+1=|W|-2\)
by the same count for \(W\). The two factors give the
required zeros. In \eqref{eq:cycles}, terms for missing
edges or repeated endpoints within an edge vanish because
their edge chains are zero. The independent pairs vanish
as above. Each remaining pair has one edge in \(U\) and
one in \(W\) sharing \(r\). Their other endpoints must be
\(j\in S\) and \(\ell\in T\), since the edges from \(r\)
to \(X,Y\) are missing.

For \(j\in S\), differentiating
\(p_U(z)=(z-\xi_r)p_S(z)p_X(z)\) at the root \(\xi_j\)
leaves only the term with \(p_S'(\xi_j)\). Thus
\[
 w_j^U K_U(\xi_r,\xi_j)=
 \frac{(\xi_r-\xi_j)p_X(\xi_j)}
      {(\xi_j-\xi_r)p_S'(\xi_j)p_X(\xi_j)}
 =-\frac1{p_S'(\xi_j)}.
\]
With \(W,T,Y,\ell\) in place of \(U,S,X,j\), the result is
\(w_\ell^W K_W(\xi_r,\xi_\ell)=-1/p_T'(\xi_\ell)\).
Reversing either edge negates both its \(K\) factor and
\(J\). The two weights for that edge keep the same product,
and \(P\) is symmetric within the pair. Therefore each of
the four choices of directions contributes the same term
as \([rj],[r\ell]\). The minus signs from the two weight
formulas cancel, and the two occurrences of \(r\) give
\(w_r^Uw_r^W\). Dividing \eqref{eq:cycles} by the nonzero
factor \(4w_r^Uw_r^W\) gives
\begin{equation}\label{eq:cycle-local}
 \sum_{j\in S,\ \ell\in T}
 \frac{J([rj],[r\ell])P_r(\xi_j,\xi_\ell)}
      {p_S'(\xi_j)p_T'(\xi_\ell)}=0.
\end{equation}

\subsubsection{Spanning the tests at the vertex}

The denominators in \eqref{eq:cycle-local} depend on
the partition. We can express every such sum using the
weights on the same set \(N\) if we include the factors
\(p_T(u)\) and \(p_S(v)\) in the test. Define the linear
functional on bivariate polynomials \(Q\) by
\[
 L_r^*(Q)=\sum_{j,\ell\in N}w_j^Nw_\ell^N
 J([rj],[r\ell])P_r(\xi_j,\xi_\ell)Q(\xi_j,\xi_\ell).
\]
Since \(N\) is the disjoint union of \(S,T\), we have
\(p_N=p_Sp_T\). At \(j\in S\), differentiation gives
\(p_N'(\xi_j)=p_S'(\xi_j)p_T(\xi_j)\), so
\(w_j^Np_T(\xi_j)=1/p_S'(\xi_j)\). At \(j\in T\),
\(w_j^Np_T(\xi_j)=0\) since \(p_T(\xi_j)=0\).
Likewise \(w_\ell^Np_S(\xi_\ell)=1/p_T'(\xi_\ell)\)
for \(\ell\in T\), and it is zero for \(\ell\in S\).
Thus \(L_r^*(p_T(u)p_S(v))\) equals the left side of
\eqref{eq:cycle-local} and is zero. Applying the same
argument with \(W\) for the first pair and \(U\) for the
second gives \(L_r^*(p_S(u)p_T(v))=0\).

\begin{samepage}
The factor \(u-v\) in Lemma~\ref{lem:order} comes from
comparing a partition with the initial one. Setting \(v=u\)
in either \(p_S(u)p_T(v)\) or \(p_A(u)p_{B_0}(v)\) gives
\(p_N(u)\). Their difference is zero at \(v=u\), so
division by \(v-u\), viewed as a monic polynomial in \(v\),
has zero remainder. We may therefore form the polynomial
\[
 Q_{S,T}(u,v)=
 \frac{p_S(u)p_T(v)-p_A(u)p_{B_0}(v)}{u-v}.
\]
\par
\end{samepage}
The numerator has degree at most \(k\) in each variable.
Multiplication by \(u-v\) raises the degree of a nonzero
polynomial by one in each variable separately, so
\(Q_{S,T}\in\mathcal P_{k-1,k-1}\). Since \(L_r^*\)
vanishes on both products in the numerator, it follows that
\(L_r^*((u-v)Q_{S,T})=0\) for every partition.

We will show that the \(Q_{S,T}\) span \(\mathcal P_{k-1,k-1}\)
by evaluating them on the \(k\)-by-\(k\) grid with
point \((\xi_{a_i},\xi_{b_j})\) in row \(i\), column \(j\).
The Lagrange polynomial for \(\xi_{a_i}\) on the row labels
has degree \(k-1\) and takes value \(1\) at \(\xi_{a_i}\)
and \(0\) at the other row labels. The corresponding
polynomial for \(\xi_{b_j}\) on the column labels has the
same property. Their product in \(u,v\) evaluates to the
array \(e_{ij}\) with a \(1\) at \((i,j)\) and zeros
elsewhere. The arrays \(e_{ij}\) form a basis of the grid
values, so evaluation is surjective. Both spaces have
dimension \(k^2\), making evaluation an isomorphism.

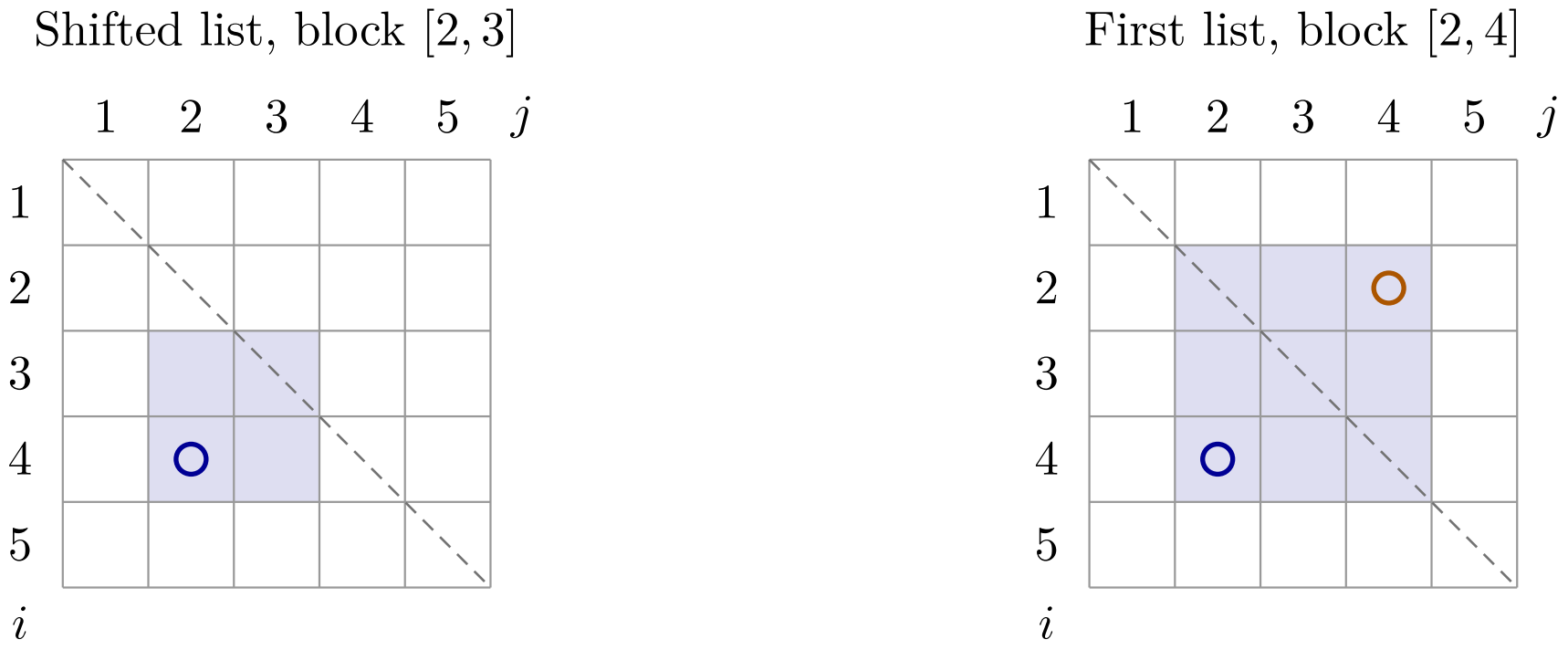
\begin{figure}[!htbp]
 \centering
 \begin{tikzpicture}[x=0.62cm,y=-0.62cm,
     every node/.style={font=\small}, gridline/.style={black!40,line width=0.42pt}]
   \foreach \offset/\shape in {0/0,12/1} {
     \begin{scope}[shift={(\offset,0)}]
       \ifnum\shape=0\relax
         \node at (3,-0.98) {Shifted list, block \([2,3]\)};
         \fill[proofblue!13] (1.5,2.5) rectangle (3.5,4.5);
       \else
         \node at (3,-0.98) {First list, block \([2,4]\)};
         \fill[proofblue!13] (1.5,1.5) rectangle (4.5,4.5);
       \fi
       \foreach \j in {0.5,1.5,...,5.5} {
         \draw[gridline] (\j,0.5)--(\j,5.5);
         \draw[gridline] (0.5,\j)--(5.5,\j);
       }
       \draw[black!55,densely dashed,line width=0.5pt] (0.5,0.5)--(5.5,5.5);
       \foreach \j in {1,...,5} {
         \node at (\j,0) {\(\j\)};
         \node at (0,\j) {\(\j\)};
       }
       \node at (5.87,0) {\(j\)};
       \node at (0,5.91) {\(i\)};
       \draw[proofblue,line width=1pt] (2,4) circle[radius=3.1pt];
       \ifnum\shape=1\relax
         \draw[prooforange,line width=1pt] (4,2) circle[radius=3.1pt];
       \fi
     \end{scope}
   }
 \end{tikzpicture}
 \caption{Two tests on the grid for \(k=5\). Entry \((i,j)\)
 represents \((\xi_{a_i},\xi_{b_j})\), and shading marks the
 nonzero entries. Among entries with \(|i-j|=2\), the shifted
 rectangle reaches only \((4,2)\). The square also reaches
 \((2,4)\). After cancelling the entries closer to the
 diagonal, use the vector from the rectangle to cancel
 \((4,2)\) in the square and isolate \((2,4)\).\figureaidisclosure}
 \label{fig:cycle-grid}
\end{figure}

At \((\xi_{a_i},\xi_{b_j})\) the term with \(p_A\) is
zero and the denominator of \(Q_{S,T}\) is nonzero.
Its value is therefore nonzero exactly when both
\(p_S(\xi_{a_i})\) and \(p_T(\xi_{b_j})\) are nonzero.
This means \(a_i\) has moved from \(A\) to \(T\) and
\(b_j\) from \(B_0\) to \(S\). Write \([\alpha,\beta]\)
for the set of integers from \(\alpha\) to \(\beta\).
A block \([\alpha,\beta]\) in the first list switches
\(a_i,b_i\) for those indices, so the nonzero entries
form the square \([\alpha,\beta]\times[\alpha,\beta]\).
A block \([\alpha,\beta]\) in the shifted list switches
\(a_{i+1},b_i\) and gives the rectangle
\([\alpha+1,\beta+1]\times[\alpha,\beta]\)
(Figure~\ref{fig:cycle-grid}).

The span of these arrays contains the \(e_{ij}\) by
induction on the distance \(|i-j|\) from the diagonal.
For distance zero, switch just \((a_i,b_i)\) in the first list.
The array has one nonzero entry at \((i,i)\), so dividing
by that entry gives \(e_{ii}\).

Let \(1\le h\le k-1\) and suppose the span contains all
\(e_{ab}\) with \(|a-b|<h\). Fix \(i,j\) with \(i-j=h\).
The block \([j,i-1]\) in the shifted list is valid because
\(1\le j\le i-1\le k-1\). Its rectangle of nonzero entries
is \([j+1,i]\times[j,i-1]\). Row minus column reaches \(h\)
only at \((i,j)\). Column minus row is at most
\((i-1)-(j+1)=h-2\). Thus every other entry in the
rectangle is at distance less than \(h\).
Subtract each such entry times its \(e_{ab}\), which is
available by induction. The remaining array is a nonzero
multiple of \(e_{ij}\), so \(e_{ij}\) belongs to the span.

The block \([j,i]\) in the first list gives the square
\([j,i]\times[j,i]\). Its only entries at distance \(h\)
are \((i,j)\) and \((j,i)\), since this distance requires
the two indices to be the ends of \([j,i]\). Cancel
the entry at \((i,j)\) using \(e_{ij}\) and the closer
entries using the vectors already available. This leaves
a nonzero multiple of \(e_{ji}\). Both sides of the
diagonal at distance \(h\) are now in the span, completing
the induction. The evaluations therefore span the grid,
so the \(Q_{S,T}\) span \(\mathcal P_{k-1,k-1}\).

\begin{samepage}
By linearity and the spanning result,
\(L_r^*((u-v)Q)=0\) for every \(Q\in\mathcal P_{k-1,k-1}\).
Let \(\mathbf s_r\) list the labels of \(N\) in the cut
order at \(r\), and let \(m_j\) be the position of \(\xi_j\)
in this list. The weight at that position is
\(\lambda_{m_j}=w_j^N\), since both use all the other
labels in \(N\). If \(j\ne\ell\), the two outward edges
\([rj],[r\ell]\) have disjoint interiors by optimality of
\(D\). Their only contribution to \(J\) is the vertex term
\(S(m_j,m_\ell)\). For \(j=\ell\) both entries are zero.
The factor \(u-v\) evaluated at \((\xi_j,\xi_\ell)\)
gives the label difference in \(L_{\mathbf s_r}\), so
\[
 0=L_r^*((u-v)Q)=L_{\mathbf s_r}(P_r,Q)
 \qquad\text{for every } Q\in\mathcal P_{k-1,k-1}.
\]
There are \(2k\) labels in \(\mathbf s_r\), and fixing the
first and third variables of \(P\) gives
\(P_r\in\mathcal P_{k-2,k-2}\). Part~1 of
Lemma~\ref{lem:order} yields \(P_r=0\).
\par
\end{samepage}

Since \(r\) was arbitrary, \(P(\xi_r,u,\xi_r,v)=0\) as a
polynomial in \(u,v\) for every \(r\). The sum of the degrees
of \(P\) in \(x,y\) is at most \(2d<n\), so
Lemma~\ref{lem:division} gives \(\Delta\mid P\).
If \(d<2\), which occurs for \(k=2,3\), this is impossible.
Since \(P\ne0\), divisibility would give
\(\deg_x P\ge\deg_x\Delta=2>d\).

If \(d\ge2\), the quotient \(P/\Delta\) is nonzero and has
degree at most \(d-2\) in each variable. It is symmetric
within each pair, so it belongs to \(V\otimes V\) by
Section~\ref{subsec:polynomials}. It has the same symmetry
or antisymmetry under pair exchange as \(P\), hence it belongs
to the same subspace. It vanishes on \(\mathcal T\), since
\(\Delta\) is nonzero on pairs of independent edges. Thus it
lies in the same kernel as \(P\) and its degree in \(x\) is two
less. This contradicts the choice of \(P\). We conclude that
\(E\) is injective on both subspaces.

For a polynomial in \(V\otimes V\), half the sum with its
pair exchange is in \(\mathcal U_+\), and half the difference
is in \(\mathcal U_-\). They add to the original polynomial,
and the two subspaces intersect only at zero because an
element of the intersection is both fixed and negated by
pair exchange. Hence their dimensions sum to
\(\dim(V\otimes V)=(\dim V)^2\). Since
\(\dim V=\binom{d+2}{2}=\binom{k}{2}\) and \(n=2k+3\),
inequality~\eqref{eq:cycle-dimension} and injectivity give
\[
 \crn(\overline{C_n})
 \ge\dim\mathcal U_++\dim\mathcal U_-
 =(\dim V)^2
 =\binom{k}{2}^{\!2}
 =\frac{(n-3)^2(n-5)^2}{64}.
\]
This proves the odd-order lower bound and completes
Theorem~\ref{thm:cycle}.

\clearpage
\section*{Complements of paths}

Let \(P_n\) be a path on \(n\) vertices. For odd \(n\ge3\), deleting
each vertex in turn from an optimal drawing of \(\overline{C_{n+1}}\)
gives \(n+1\) drawings of \(\overline{P_n}\). Each crossing has four
distinct endpoints and survives exactly \(n-3\) of the deletions. Since
\(\overline{C_n}\subseteq\overline{P_n}\), Theorem~\ref{thm:cycle}
gives
\[
 \crn(\overline{C_n})\le\crn(\overline{P_n})
 \le\frac{n-3}{n+1}\crn(\overline{C_{n+1}})
 =\crn(\overline{C_n})=H(n-2).
\]

For \(n=2k\ge4\), the edges of slopes \(0\) and \(k-1\) in the
cylindrical drawing of Section~\ref{subsubsec:matching-even-upper}
form a Hamiltonian cycle. Each such edge has \(\binom{k-1}{2}\)
crossings, of which \(k-2\) are with edges of the other slope.
Deleting all its edges except one vertical edge leaves
\(\overline{P_{2k}}\). Counting the removed crossings gives
\[
 \crn(\overline{P_{2k}})
 \le H(2k)-(2k-1)\binom{k-1}{2}+(k-1)(k-2)
 =H(2k-2).
\]
We conjecture that \(\crn(\overline{P_n})=H(n-2)\) for every
even \(n\ge4\).

For \(n=8\), the graph \(\overline{P_8}\) has \(21\) edges.
The planar edge bound gives
\[
\crn(\overline{P_8})
\ge 21-3\cdot8+6
=3
=H(6).
\]
Together with the upper bound above, this proves equality.

For \(n=10\), the graph \(\overline{P_{10}}\) has \(36\)
edges. By the linear crossing bound of Pach et al.\
\cite[Theorem~2]{pach-et-al},
\[
\begin{aligned}
\crn(\overline{P_{10}})
&\ge \frac73\cdot36-\frac{25}{3}(10-2)\\
&=\frac{52}{3}.
\end{aligned}
\]
Since the crossing number is an integer,
\[
\crn(\overline{P_{10}})
\ge18=H(8).
\]
Thus equality also holds for \(n=10\).

\section*{Declaration of generative AI and AI-assisted technologies}

The author used ChatGPT (OpenAI) to edit the text and assist with
the TikZ figure code.

In Lemma~\ref{lem:interpolation}, ChatGPT assisted with the
degree-bounded interpolation and the double-zero argument,
including the range \(k\ge3\). It also assisted with the proof of
odd-order surjectivity in Lemma~\ref{lem:order} and helped check
the symmetries of \(P/\Delta\) under within-pair swaps and pair
exchange. It also helped check the deletion of \(pq\) and the bound
of \(n-4\) on crossing survival in the even-order reduction for a
Hamiltonian cycle. The author independently checked the proofs and
takes full responsibility for the content of the article.

\end{document}